\documentclass[10pt]{article}
\usepackage[utf8]{inputenc}
\usepackage[T1]{fontenc}

\usepackage{amsmath, amssymb, amsthm}

\usepackage[all]{xy}
\usepackage{tikz-cd}
\tikzcdset{
  diagrams={>={Straight Barb[scale=0.6]}}
}

\usepackage{xcolor}
\usepackage{hyperref}

\usepackage[parfill]{parskip}

\makeatletter
\AtBeginDocument{%
  \def\deferred@thm@head#1{%
    \if@inlabel \indent \par \fi
    \if@nobreak
      \adjust@parskip@nobreak
    \else
      \addpenalty\@beginparpenalty
      \addvspace\@topsep
    \fi
    \global\@inlabeltrue
    \everypar\dth@everypar
    \sbox\@labels{\normalfont#1}%
    \ignorespaces}}
\makeatother

\theoremstyle{plain}
\newtheorem{teo}{Theorem}
\newtheorem{prop}{Proposition}
\newtheorem{lem}{Lemma}
\newtheorem{cor}{Corollary}

\theoremstyle{definition}
\newtheorem{defi}{Definition}
\newtheorem{example}{Example}
\newtheorem{ej}{Example}
\newtheorem{problem}{Problem}

\theoremstyle{remark}
\newtheorem{obs}{Remark}

\newcommand{\Ker}{\operatorname{Ker}}
\newcommand{\Coker}{\operatorname{Coker}}
\newcommand{\id}{\operatorname{id}}

\newcommand{\Hom}{\operatorname{Hom}}
\newcommand{\Ext}{\operatorname{Ext}}

\newcommand{\ws}{\mathrm{ws}}
\newcommand{\ex}{\mathrm{ex}}
\newcommand{\pd}{\operatorname{pd}}
\newcommand{\ch}{\operatorname{ch}}

\newcommand{\coch}{\operatorname{coch}}

\newcommand{\ho}{\operatorname{ho}}

\newcommand{\Ima}{\operatorname{Im}}

\newcommand{\T}{\mathbf{Top}}
\newcommand{\pT}{\mathbf{Top_*}}
\newcommand{\A}{\mathbf{Ab}}
\newcommand{\TA}{\mathbf{TA}}
\newcommand{\HTA}{\mathbf{HTA}}
\newcommand{\LCA}{\mathbf{LCA}}

\newcommand{\Z}{\mathbb{Z}}

\newcommand{\R}{\mathbb{R}}
\newcommand{\Torus}{\mathbb{T}}

\title{Weak-split extensions and derived functors in topological abelian groups}

\author{L.\,J.~Hern\'andez--Paricio\thanks{Departamento de Matem\'aticas y
Computaci\'on, Universidad de La Rioja, Logro\~no, Spain. Research group
``Geometr\'{\i}a, Topolog\'{\i}a e Historia de las Matem\'aticas''.
E-mail: \texttt{luis-javier.hernandez@unirioja.es}.
ORCID: \texttt{0000-0003-4528-7781}.}}

\date{}

\begin{document}

\maketitle

\begin{abstract}
An extension of topological abelian groups is weak-split if its quotient map
admits a continuous pointed section; its middle term is then homeomorphic,
but not necessarily isomorphic, to the product of the other two. We develop
a relative homological algebra for weak-split extensions. They form an
exact structure, in the sense of Quillen, on the category of all
topological abelian groups, whose projective objects are the retracts of
free topological abelian groups. Using canonical free resolutions we define
relative extension groups $\Ext^{n,\ws}_{\TA}(A,B)$ for all topological
abelian groups $A,B$ and all $n\geq0$, and we show that they classify
$n$-fold weak-split extensions, with the Baer sum as group operation. We
compare these groups with the classical groups $\Ext^n$ of abelian groups
and with Moskowitz's homological algebra of locally compact abelian groups,
and we show that, for Hausdorff groups, the resulting projective dimension
agrees with the one studied by Nummela and by Mack, Morris and Ordman. We
conclude with the open problem, raised by Nummela, of the existence of
topological abelian groups of weak-split projective dimension greater than
one, which we reduce to the Hausdorff case.
\end{abstract}

\medskip


\medskip


\tableofcontents
\section{Introduction}

Let $\T$ denote the category of topological spaces, $\pT$ the category of
pointed topological spaces, $\A$ the category of abelian groups, and $\TA$
the category of topological abelian groups.
Throughout this paper all homomorphisms between topological abelian groups
are assumed to be continuous.

Given topological abelian groups $A$ and $B$, an \emph{extension} of $B$ by
$A$ in the category $\TA$ is a short exact sequence
\[
E=(B \xrightarrow{\,j\,} X \xrightarrow{\,p\,} A),
\]
where $p$ is a quotient homomorphism and $j$ identifies $B$ with the kernel
of $p$.
Among such extensions, a distinguished class is formed by the
\emph{weak-split extensions}, namely those extensions for which the quotient
map $p\colon X\to A$ admits a continuous pointed section
${\bf s}\colon A\to X$.
For a weak-split extension $E$, the topological space underlying $X$ is
homeomorphic to the product $B\times A$. Nevertheless, in general $X$ need
not be algebraically isomorphic to the direct product $B\oplus A$.
This discrepancy between the topological and algebraic structures is the
starting point of the theory developed in this paper.

In a recent joint work with M.\,V.~Ferrer-Gonz\'alez and
S.~Hern\'andez-Mu\~noz~\cite{ERA2026}, we undertook a systematic study of
weak-split extensions as geometric and algebraic objects. In particular, for
two topological abelian groups $A$ and $B$, we described the abelian group
$E^{\ws}_{\TA}(A,B)$ of weak-split extensions of $B$ by $A$, modulo extension
isomorphisms. Two concrete descriptions were obtained: one in terms of all
possible topological group structures on the product space $B\times A$
compatible with the given subgroup and quotient, and another in terms of
quotients of suitable groups of continuous cocycles. Several examples were
analyzed, including extensions related to the Bohr topology, showing that
$E^{\ws}_{\TA}(A,B)$ may be nontrivial even when the underlying topological
space splits.

 The purpose of the present paper is to place this theory in a homological algebra framework. Rather than studying weak-split extensions individually, our goal is to develop a relative homological theory in which they arise as derived functors. The guiding philosophy goes back to the classical work of Cartan and Eilenberg: extension classes should be understood through projective resolutions and derived functors. The relation between resolutions, derived functors, and homological dimensions was further developed by Osofsky~\cite{Osofsky1974}. 

Motivated by these ideas, we introduce in this paper a notion of
\emph{$\ws$-projective object} in the category $\TA$.
Roughly speaking, a topological abelian group $P$ is $\ws$-projective if it
has the lifting property with respect to surjective continuous homomorphisms
that admit continuous pointed sections.

Using the adjunction between pointed topological spaces and free topological
abelian groups, we construct canonical \emph{$\ws$-projective resolutions} of
topological abelian groups.
\[
\cdots \longrightarrow F_2 \longrightarrow F_1 \longrightarrow F_0
\longrightarrow A,
\]
where each $F_n$ is $\ws$-projective.
This allows us to define derived functors of additive contravariant functors
on $\TA$.
Since additive contravariant functors transform chains into cochains, applying such a functor to a $\ws$-projective resolution produces a cochain complex whose cohomology defines the corresponding relative derived functors.

In particular, given a topological abelian group $B$, we consider the
contravariant additive functor
\[
\Hom_{\TA}(-,B)\colon \TA \longrightarrow \A,
\]
and define its derived functors
\[
\Ext^{n,\ws}_{\TA}(A,B), \qquad n\geq 0.
\]

The new results of this paper are the following.
\begin{itemize}
\item Weak-split extensions form an exact structure on the additive
category $\TA$, in the sense of Quillen, with enough projective objects;
it is the exact structure determined by the free topological abelian
groups, and its projective objects, the $\ws$-projective objects, are the
retracts of free topological abelian groups
(Proposition~\ref{exact-structure}).
\item $\ws$-projective objects are algebraically free, and for Hausdorff
groups they coincide with the relative projectives considered by Nummela
and by Mack, Morris and Ordman (Corollary~\ref{ws-proj-free},
Proposition~\ref{hausdorff-projectives}). In particular, Nummela's
characterization of the projective locally compact groups as the discrete
free abelian groups holds for $\ws$-projectivity
(Corollary~\ref{LCA-projectives}).
\item The relative groups $\Ext^{n,\ws}_{\TA}$ are compared with the
classical groups $\Ext^n_{\A}$ by means of a long exact sequence whose
remaining terms measure the difference between algebraic and continuous
homomorphisms (Theorem~\ref{comparison}).
\item The non-Hausdorff part of a topological abelian group is governed by
homological algebra in $\A$: every group is a weak-split extension of its
Hausdorff quotient by a group with the trivial topology, and
$\Ext^{n,\ws}_{\TA}$ with trivial topology in either variable reduces to
$\Ext^n_{\A}$. As a consequence, $\pd_{\ws}$ agrees with the projective
dimension of Nummela and Mack--Morris--Ordman for Hausdorff groups, and the
existence of groups with $\pd_{\ws}\ge2$ reduces to the Hausdorff case
(Section~\ref{sec:hausdorff-reduction}).
\item The theory is compared with Moskowitz's homological algebra of locally
compact abelian groups and with the groups of all extensions studied by
Fulp and Griffith and by Bello: $E^{\ws}_{\TA}(A,B)$ is a subgroup of the
group of all extensions, it vanishes when $A$ is connected and $B$ is
totally disconnected (so that, for instance, $E^{\ws}_{\TA}(\Torus,\Z)=0$,
whereas $\Z\to\R\to\Torus$ generates all extensions of $\Z$ by $\Torus$),
and $\Ext^{n,\ws}_{\TA}$ commutes with products in the second variable
(Section~\ref{sec:moskowitz}).
\item We point out that the abelian case of the results of Nummela and of
Mack, Morris and Ordman on projective dimension is stated there without
proof (Remark~\ref{pdim}).
\end{itemize}

Once Proposition~\ref{exact-structure} is established, a number of
results follow from the general homological algebra of exact categories
with enough projectives~\cite{Buhler2010,Yoneda1960}: the comparison
theorem for $\ws$-projective resolutions, the long exact sequences in both
variables, the relative Schanuel lemma and the characterizations of
$\pd_{\ws}$, and the description of $\Ext^{n,\ws}_{\TA}(A,B)$ as the group
of $n$-fold weak-split extensions with the Baer sum, which for $n=1$
identifies $\Ext^{1,\ws}_{\TA}(A,B)$ with the group $E^{\ws}_{\TA}(A,B)$
studied in~\cite{ERA2026}. We state these results in the weak-split setting
and use them freely.
In this extended version we also give direct proofs adapted to the
topological setting.

Homological algebra in categories of topological abelian groups goes back
to Moskowitz~\cite{Moskowitz1967}, who worked in the category of locally
compact abelian groups, taking all (proper) extensions as admissible short
exact sequences. In that setting the projective objects are the groups
$\R^n\times\Z^{(\sigma)}$, projective resolutions exist only for groups
without small subgroups, and the resulting $\Ext$ functors are defined on
suitable subcategories and vanish in degrees $\ge2$. The group of all
extensions of locally compact abelian groups was studied by Fulp and
Griffith~\cite{FulpGriffith1971}, and the group of all extensions of
Hausdorff topological abelian groups by Bello~\cite{BELLO2017379};
weak-split extensions were first studied systematically in Bello's
thesis~\cite{bello} (see also~\cite{BELLO20161607}). Our approach differs in
two respects: we work in the whole category $\TA$, and only weak-split
extensions are admissible. As a consequence, every object has a canonical
projective resolution and $\Ext^{n,\ws}_{\TA}$ is defined on all of $\TA$.

The existence of $\ws$-projective resolutions also makes it possible to
introduce a homological dimension adapted to the weak-split setting: the
\emph{$\ws$-projective dimension} $\pd_{\ws}(A)$ is the least length of a
$\ws$-projective resolution of $A$, and, as in the classical case,
$\pd_{\ws}(A)\le n$ if and only if $\Ext^{n+1,\ws}_{\TA}(A,-)=0$
(Corollary~\ref{pd-Ext}). An important precedent is the work of
Nummela~\cite{Nummela73} and of Mack, Morris and
Ordman~\cite{MackMorrisOrdman1973}, who studied projective dimension in the
category $\HTA$ of Hausdorff topological abelian groups, relative to
continuous epimorphisms admitting continuous sections; for Hausdorff groups
this projective dimension coincides with $\pd_{\ws}$
(Proposition~\ref{hausdorff-comparison}). They proved that, for a
$k_\omega$-group $X$, the kernel of the canonical morphism from the Graev
free topological group on $X$ onto $X$ is again a Graev free topological
group, and they stated the abelian analogue, from which
$\pd_{\ws}(A)\le1$ would follow for every abelian $k_\omega$-group $A$, with
equality for compact non-discrete $A$. As explained in Remark~\ref{pdim},
the abelian case is stated there without proof, and we shall not rely on
it. This leads to the following open problem, already raised by
Nummela~\cite{Nummela73}, who conjectured that not every topological abelian
group has projective dimension at most one.

\medskip
\noindent\textbf{Open Problem.} Does there exist a topological abelian group
$X$ such that $\pd_{\ws}(X)>1$? Equivalently, do there exist topological
abelian groups $A$ and $B$ such that $\Ext^{2,\ws}_{\TA}(A,B)\neq0$?
\medskip

By Corollary~\ref{hausdorff-reduction-cor}, it suffices to look for
Hausdorff examples. To the best of our knowledge, no topological abelian
group of $\ws$-projective dimension greater than one is currently known.

The paper is organized as follows. Section~\ref{sec:prelim} recalls free
topological abelian groups and the pre-abelian structure of $\TA$ and of its
subcategories $\HTA$ and $\LCA$. In Section~\ref{sec:wsproj} we introduce
weak-split homomorphisms and $\ws$-projective objects, and in
Section~\ref{sec:wsext} we show that weak-split extensions form an exact
structure and study the Hausdorff quotient of a topological abelian group.
Section~\ref{sec:resolutions} is devoted to $\ws$-projective resolutions,
the comparison theorem, the relative Schanuel lemma and the
$\ws$-projective dimension. The groups $\Ext^{n,\ws}_{\TA}$ and their long
exact sequences are introduced in Section~\ref{sec:Ext}, and
Section~\ref{sec:wses} identifies $\Ext^{1,\ws}_{\TA}$ with the group of
weak-split extensions. In Section~\ref{sec:hausdorff-reduction} we compare
non-Hausdorff and Hausdorff groups and reduce the open problem to the
Hausdorff case. Section~\ref{comparisons} compares $\Ext^{n,\ws}_{\TA}$
with $\Ext^n_{\A}$ and with Moskowitz's theory, and
Section~\ref{sec:yoneda} contains the Yoneda description of the higher
extension groups. We close with some further directions in
Section~\ref{sec:further}.
This is an extended version of the paper, containing complete proofs of
several results that are also special cases of general facts on exact
categories.

\section{Preliminaries}\label{sec:prelim}

\subsection{Free topological abelian groups}\label{ftag}

The existence of free topological and free topological abelian groups is a highly nontrivial fact.
The complete proof of the existence theorem for Tychonoff spaces appeared in the seminal work of A.\,A.~Markov~\cite{Markov1945} (see also~\cite{Markov1962}). 
Significant simplifications and refinements of the original construction were later introduced independently by T.~Nakayama~\cite{Nakayama1943} and M.\,I.~Graev~\cite{Graev1948} (see also~\cite{Graev1962}).

Further existence results were obtained independently by P.~Samuel~\cite{Samuel} and S.~Kakutani~\cite{Kakutani1944} by non-constructive methods. 
As a consequence of these arguments, the existence of free topological groups follows without requiring an explicit construction.

From a categorical viewpoint, the existence of free topological (abelian) groups on arbitrary pointed or non-pointed topological spaces can be deduced from the \emph{General Adjoint Functor Theorem}, classically attributed to Freyd and proposed as an exercise in~\cite{Freyd}. A complete proof can be found, for example, in~\cite{MacLane}. 
The application of this theorem to free topological groups and free topological abelian groups is discussed in~\cite{Wyler,Porst}.

In this paper, we shall assume the existence of the relevant adjoint pairs without reproducing their proofs.

We denote by $\T$ the category of topological spaces, by $\pT$ the category of pointed topological spaces, by $\A$ the category of abelian groups, and by $\TA$ the category of topological abelian groups.

As a consequence of the above-mentioned results, there exist adjoint pairs
\[
\xymatrix{
\pT \ar@<1ex>[r]^{F} & \TA \ar@<1ex>[l]^{U}
}
\qquad
\xymatrix{
\T \ar@<1ex>[r]^{F_M} & \TA \ar@<1ex>[l]^{V}
},
\]
where $F(X)$, also written $FX$, denotes the Graev free topological abelian group generated by a pointed space $X$, $F_M(Y)$ denotes the Markov free topological abelian group generated by a space $Y$, and $U$, $V$ are the corresponding forgetful functors.

We also have the adjunction
\[
\xymatrix{
\T \ar@<1ex>[r]^{(\cdot)^+} & \pT \ar@<1ex>[l]^{u}
},
\]
where $(\cdot)^+(Y)=Y^+=Y\sqcup\{\ast\}$ and $u$ is the forgetful functor. 
Observe that $F_M(Y)=F(Y^+)$ and that, for a pointed topological space $X$, one has
\[
F_M(u(X)) \cong F(X)\oplus \mathbb{Z}.
\]

\medskip

\medskip
The relevance of free topological abelian groups in the present work lies in
the fact that they provide natural examples of $\ws$-projective objects.
Indeed, the adjunctions described above allow us to construct canonical
$\ws$-projective resolutions of arbitrary topological abelian groups, which
will be used throughout the paper to define and study derived functors in the
category $\TA$.

\begin{obs} \label{free-free} Let $(X,x_0)$ be a based Tychonoff space and let $F(X,x_0)=FX$ denote the Graev free topological abelian group on $X$. A classical result of Graev shows that the underlying abstract group of $F(X,x_0)$ is the free abelian group generated by $X\setminus\{x_0\}$.  Equivalently,  $F(X,x_0)$ is the free abelian group of the based set $(X,x_0)$.
Consequently, every Graev free topological abelian group is algebraically free and therefore projective in the category $\A$ of abelian groups.
This is the abelian counterpart of Graev's construction of free topological groups and may be found, for example, in \cite{Graev1951}. See also \cite{MorrisPestov1993}, where it is explicitly recalled that the Graev free abelian topological group is algebraically free on $X\setminus\{x_0\}$. \end{obs}

\begin{obs}\label{free-algebraic}
The algebraic part of Remark~\ref{free-free} holds for an arbitrary pointed
space $(X,x_0)$: the underlying group of $FX$ is the free abelian group
$\Z[X]_0$ on $X\setminus\{x_0\}$, the free generators being the images
$\boldsymbol\sigma_X(x)$, $x\neq x_0$, under the canonical pointed map
$\boldsymbol\sigma_X\colon X\to FX$. Indeed, the subgroup of $FX$
generated by $\boldsymbol\sigma_X(X)$, with the subspace topology, has the
universal property of $FX$, so $FX$ is generated by $\boldsymbol\sigma_X(X)$.
On the other hand, every map into a space with the trivial topology is
continuous; hence the canonical pointed map from $X$ to $\Z[X]_0$, endowed
with the trivial topology, induces a continuous homomorphism
$\varphi\colon FX\to\Z[X]_0$. If $\psi\colon\Z[X]_0\to FX$ is the
homomorphism sending $x$ to $\boldsymbol\sigma_X(x)$, then $\varphi\psi=\id$
and $\psi$ is surjective, so $\psi$ is an isomorphism of groups. The same
holds for $F_MY=F(Y^+)$. Moreover, if $X$ is a Tychonoff space, then $FX$ is
the classical Graev free topological abelian group, which is Hausdorff~\cite{Graev1948}.
\end{obs}

\noindent
\textbf{Agreement on notation.}
For simplicity of notation, throughout the paper we shall identify a topological abelian group $H$ with its underlying pointed space $UH$ whenever no confusion may arise, and simply write $UH=H$. 
In some situations it will be important to distinguish between morphisms in $\pT$ (continuous pointed maps) and morphisms in $\TA$ (continuous homomorphisms). 
In those cases, we shall use bold symbols to emphasize continuous maps that are not required to be homomorphisms.

\subsection{Pre-abelian categories and chain complexes}

An additive category $\mathcal{A}$ is an $\A$-enriched category, that is, each hom-set $\mathrm{Hom}_{\mathcal{A}}(A_1,A_2)$ is an abelian group, and $\mathcal{A}$ admits finite products. In particular, $\mathcal{A}$ has a zero object, which is both initial and terminal.

Let $f\colon X\to X'$ be a morphism in $\mathcal{A}$. A morphism $i\colon N\to X$ is called a \emph{kernel} of $f$ if $fi=0$ and for every morphism $g\colon N'\to X$ with $fg=0$, there exists a unique morphism $\bar g\colon N'\to N$ such that $g=i\bar g$. Dually, one defines the \emph{cokernel} of $f$.

\begin{defi}
An additive category $\mathcal{A}$ is called \emph{pre-abelian} if every morphism admits both a kernel and a cokernel.
\end{defi}

A \emph{chain complex} $\mathbf{C}$ in a pre-abelian category $\mathcal{A}$ is a sequence
\[
\xymatrix{
\cdots \ar[r]^{d_{q+1}} & C_{q+1} \ar[r]^{d_q} & C_q \ar[r]^{d_{q-1}} & C_{q-1} \ar[r] & \cdots
}
\]
such that $d_q d_{q+1}=0$ for all $q\in\mathbb{Z}$. The morphisms $d_q$ are called differentials.

A morphism $\mathbf{f}\colon\mathbf{C}\to\mathbf{C'}$ is a collection of morphisms $f_q\colon C_q\to C'_q$ satisfying $d'_q f_q=f_{q-1} d_q$. 
Two morphisms $\mathbf{f},\mathbf{g}$ are said to be \emph{homotopic} if there exists a family $F_q\colon C_q\to C'_{q+1}$ such that
\[
d'_{q+1}F_q+F_{q-1}d_q = f_q-g_q.
\]

Given a chain complex $\mathbf{C}$ and $q\in\mathbb{Z}$, one considers the natural diagram involving kernels and cokernels
\[
\xymatrix{
 & \Ker(d_{q+1}) \ar[d]^{k_{q+1}} \\
 C_{q+2} \ar[r]^{d_{q+2}} & \ar[d]^{p_{q+1}}  C_{q+1} \ar[r]^{d_{q+1}} & C_q \ar[r]^{d_q} & C_{q-1} \\
 & \mathrm{Coker}(k_{q+1}) \ar@{.>}[r]_{i_q} & \Ker(d_q) \ar[u]^{k_q}
}
\]
which induces a canonical morphism $i_q\colon \mathrm{Coker}(k_{q+1})\to\Ker(d_q)$. The \emph{$q$-th homology object} of $\mathbf{C}$ is defined by
\[
H_q(\mathbf{C})=\mathrm{Coker}\bigl(
\xymatrix{
\mathrm{Coker}(k_{q+1}) \ar[r]^{i_q} & \Ker(d_q)
}
\bigr).
\]

This formulation of homology in pre-abelian categories will be essential in
what follows, since the category $\TA$ fails to be abelian, while still
admitting kernels, cokernels, and a well-behaved homological theory.
This definition of homology in a pre-abelian category goes back to the work of Palamodov and is standard in the theory of quasi-abelian and pre-abelian categories; see, for example, \cite{Palamodov,RichmanWalker}.

In abelian categories, this definition reduces to the classical quotient
\[
H_q(\mathbf{C})=\Ker(d_q)/\mathrm{Im}(d_{q+1}).
\]

In general pre-abelian categories, the object $H_q(\mathbf C)$ defined above is functorial in the complex $\mathbf C$, whereas the naive quotient $\Ker(d_q)/\mathrm{Im}(d_{q+1})$ need not be available as an object of the category

A chain complex is called \emph{positive} if $C_q=0$ for $q<0$, and \emph{augmented} if $C_q=0$ for $q<-1$.

Exactness in pre-abelian categories will always be understood in the homological sense.

\begin{defi}
A chain complex $\mathbf{C}$ is said to be \emph{exact at $C_q$} if $H_q(\mathbf{C})=0$. 
A (long) exact sequence in a pre-abelian category is a chain complex which is exact at every degree.
A \emph{short exact sequence} is a sequence
\[
\xymatrix{
0 \ar[r] & X \ar[r]^i & Y \ar[r]^p & Z \ar[r] & 0
}
\]
which is exact at $X$, $Y$ and $Z$.
\end{defi}

\subsection{The pre-abelian category $\TA$}\label{cokernels}

Let $f\colon A\to B$ be a morphism in $\TA$. The kernel of $f$ is the subgroup
\[
\Ker(f)=\{a\in A\mid f(a)=0\}
\]
equipped with the subspace topology. The inclusion $\Ker(f)\hookrightarrow A$ is the kernel of $f$ in $\TA$.

The cokernel of $f$ is given by the quotient homomorphism
\[
B \longrightarrow B/\mathrm{Im}(f)
\]
equipped with the quotient topology. This map is open, and the quotient is a topological abelian group.

\begin{teo}
The category $\TA$ is pre-abelian.
\end{teo}

\begin{proof} The description of kernels and cokernels given above immediately shows that every morphism in $\TA$ admits both a kernel and a cokernel. \end{proof}

\begin{example}
Let $A$ be an abelian group, and consider $A_{\mathrm{dis}}$ and $A_{\mathrm{tri}}$, the group $A$ endowed respectively with the discrete and trivial topologies. The identity map
\[
1\colon A_{\mathrm{dis}}\longrightarrow A_{\mathrm{tri}}
\]
is a continuous homomorphism which is simultaneously a monomorphism and an epimorphism, but not an isomorphism. Hence, $\TA$ is not an abelian category.
\end{example}

\begin{obs}
The fact that $\TA$ is pre-abelian but not abelian is a fundamental reason for
the approach adopted in this paper.
In particular, standard projective resolutions are not available in general,
and it becomes natural to work with a distinguished class of epimorphisms and
relative projective objects.
This situation parallels the classical development of projective dimension in
other non-abelian contexts; see, for instance, the work of Mack, Morris and
Ordman~\cite{MackMorrisOrdman1973},
where suitable classes of projective objects are used in place of ordinary projectives,
 and the homological perspective emphasized
by Osofsky~\cite{Osofsky1974}.
\end{obs}

We denote by $\HTA$ the full subcategory of $\TA$ whose objects are the
Hausdorff topological abelian groups, and by $\LCA$ the full subcategory of
$\HTA$ whose objects are the locally compact Hausdorff topological abelian
groups, so that $\LCA\subseteq\HTA\subseteq\TA$.

\begin{obs}
The categories $\HTA$ and $\LCA$ are also pre-abelian. Kernels in $\HTA$ and
in $\LCA$ coincide with kernels in $\TA$, but the cokernel of
$f\colon A\to B$ in $\HTA$ or in $\LCA$ is given by $B/\overline{f(A)}$,
where $\overline{f(A)}$ denotes the closure of $f(A)$ in $B$
(cf.~\cite[Remark~1]{ERA2026}). Consequently, the inclusion functors
$\LCA\hookrightarrow\TA$ and $\HTA\hookrightarrow\TA$ do not preserve
cokernels. This illustrates that homological constructions in $\TA$ do not
in general restrict directly to $\HTA$ or $\LCA$.
\end{obs}

\section{Weak-split homomorphisms and $\ws$-projective objects in $\TA$}\label{sec:wsproj}

Let $p\colon A \to B$ be a morphism in $\TA$. Recall that $p$ is a
\emph{split homomorphism} if it admits a continuous group homomorphic section
$s\colon B \to A$, that is, $ps=\id_B$.

In this section we introduce a weaker notion of splitting, where the existence
of a section is required only at the level of pointed continuous maps,
without compatibility with the group structure. This weakening leads to a
relative notion of projectivity adapted to topological considerations.

\begin{defi}\label{WSprojective}
Let $p\colon A \to B$ be a morphism in $\TA$.
We say that $p$ is a \emph{weak-split homomorphism} if there exists a
\emph{continuous pointed map}
\[
{\bf s}\colon B \to A
\]
such that
\[
p{\bf s}=\id_B
\qquad\text{and}\qquad
{\bf s}(0)=0 .
\]
We denote by $\mathcal{WS}$ the class of all weak-split homomorphisms in $\TA$.

An object $P$ in $\TA$ is said to be \emph{$\ws$-projective} if for every
$p\colon A \to B$ in $\mathcal{WS}$ and every morphism
$f\colon P \to B$ in $\TA$, there exists a morphism
$\tilde f\colon P \to A$ in $\TA$ such that $p\tilde f=f$.
\end{defi}

\medskip

The requirement that the section be pointed is inessential, as shown by the
following elementary observation.

\begin{lem}\label{nonpointed}
Let $p\colon A \to B$ be a morphism in $\TA$.
The following statements are equivalent:
\begin{itemize}
\item[(i)] There exists a pointed continuous section
${\bf s}\colon B \to A$, i.e.\ $p{\bf s}=\id_B$ and ${\bf s}(0)=0$;
\item[(ii)] There exists a continuous section
${\bf t}\colon B \to A$, i.e.\ $p{\bf t}=\id_B$.
\end{itemize}
\end{lem}

\begin{proof}
If ${\bf t}$ is a continuous section, define
\[
{\bf s}(b)={\bf t}(b)-{\bf t}(0).
\]
Then ${\bf s}$ is continuous, satisfies ${\bf s}(0)=0$, and
$p{\bf s}=\id_B$.
The converse implication is immediate.
\end{proof}

\medskip

We now record the basic examples arising from free topological abelian groups.

For a topological abelian group $H$, we denote by
\[
\varepsilon_H\colon FH \to H
\]
the counit of the free--forgetful adjunction, and by
\[
{\boldsymbol{\sigma}}\colon H \to FH
\]
the unit.

\begin{ej}\label{example-F}
For every topological abelian group $H$, the counit
$\varepsilon_H\colon FH \to H$ is a weak-split homomorphism, and the unit
${\boldsymbol{\sigma}}\colon H \to FH$ is a pointed continuous section.
\end{ej}

Similarly, recall that $F_M$ denotes the Markov (non-pointed) free topological abelian group functor. For a topological abelian group $H$, we write
\[
\epsilon_H \colon F_MH \to H
\]
for the counit, and
\[
\boldsymbol{\tau} \colon H \to F_MH
\]
for the unit.

\begin{ej}\label{example-A}
For every topological abelian group $H$, the counit
$\epsilon_H\colon F_MH \to H$ is a weak-split homomorphism, with pointed continuous
section ${\boldsymbol{\tau}}$.
\end{ej}

The weak-split morphisms in
Examples~\ref{example-F} and~\ref{example-A} are related by the natural
decomposition $F_MH \cong FH \oplus \mathbb{Z}$, 
the projection onto the first factor induces a morphism $F_MH\to FH$ yielding the commutative diagram
\[
\xymatrix{
F_MH \ar[r]^{\varepsilon_H + 0} \ar[d]_{\id_{FH}+0} &
H \ar[d]^{\id_H} \\
FH \ar[r]^{\varepsilon_H} & H .
}
\]

\medskip

Free topological abelian groups provide the basic class of
$\ws$-projective objects.

\begin{ej}\label{ffree}
Let $X$ be a pointed topological space. Then the free topological abelian group
$FX$ is $\ws$-projective.

Indeed, let
\[
p\colon A\longrightarrow B
\]
be a weak-split homomorphism, let
\[
\mathbf{s}\colon B\longrightarrow A
\]
be a pointed continuous section of $p$, and let
\[
f\colon FX\longrightarrow B
\]
be a continuous homomorphism. The idea is to lift $f$ first on the set of
free generators. If
\[
\boldsymbol{\sigma}_X\colon X\longrightarrow FX
\]
denotes the canonical pointed continuous map, then
\[
\mathbf{s}f\boldsymbol{\sigma}_X\colon X\longrightarrow A
\]
is a pointed continuous map. By the universal property of $FX$, it extends
uniquely to a continuous homomorphism
\[
\widetilde f\colon FX\longrightarrow A.
\]
Since $p\mathbf{s}=\id_B$, the homomorphisms $p\widetilde f$ and $f$ agree
on the generators $X$. Hence, again by the universal property of $FX$,
\[
p\widetilde f=f.
\]
Therefore $FX$ is $\ws$-projective.
\end{ej}

\begin{ej}\label{afree}
Let $Y$ be a topological space. Then the Markov free topological abelian
group $F_MY$ is $\ws$-projective.

The proof is analogous to that of Example~\ref{ffree}, using the universal
property of $F_MY$ on the space $Y$.
\end{ej}

\begin{prop}\label{ws-projective-characterization}
An object $P$ of $\TA$ is $\ws$-projective if and only if it is a retract,
in $\TA$, of a free topological abelian group.
\end{prop}

\begin{proof}
If $P$ is a retract of a $\ws$-projective object, then $P$ itself is
$\ws$-projective.
Conversely, if $P$ is $\ws$-projective, the counits
$\varepsilon_P\colon FP \to P$ and $\epsilon_P\colon F_MP \to P$
are weak-split homomorphisms, hence the identity of $P$ admits lifts,
showing that $P$ is a retract of both $FP$ and $F_MP$ in $\TA$.
\end{proof}

\begin{cor}\label{ws-proj-free}
The underlying group of every $\ws$-projective object is a free abelian group.
\end{cor}

\begin{proof}
By Proposition~\ref{ws-projective-characterization}, $P$ is a retract of
$FP$, which is algebraically free by Remark~\ref{free-algebraic}. Hence $P$
is projective in $\A$, that is, free.
\end{proof}

Recall that $\HTA$ denotes the full subcategory of Hausdorff groups
(Section~\ref{cokernels}). The relative projectivity studied by Nummela~\cite{Nummela73} and by Mack,
Morris and Ordman~\cite{MackMorrisOrdman1973} takes place in $\HTA$: a
Hausdorff group $P$ is \emph{$\HTA$-$\ws$-projective} if it has the lifting
property of Definition~\ref{WSprojective} with respect to the weak-split
homomorphisms $p\colon A\to B$ with $A$ and $B$ Hausdorff (by
Lemma~\ref{nonpointed}, it is irrelevant whether the sections are required
to be pointed). Since $\mathcal{WS}$ also contains weak-split homomorphisms
between non-Hausdorff groups, this is a priori a weaker condition.
Nevertheless, both notions agree.

\begin{prop}\label{hausdorff-projectives}
A Hausdorff topological abelian group is $\ws$-projective if and only if it
is $\HTA$-$\ws$-projective.
\end{prop}

\begin{proof}
One implication is trivial. Conversely, let $P$ be $\HTA$-$\ws$-projective.
As a Hausdorff topological group, $P$ is a Tychonoff space, so $FP$ is
Hausdorff by Remark~\ref{free-algebraic}. By Example~\ref{example-F}, the
counit $\varepsilon_P\colon FP\to P$ is a weak-split homomorphism between
Hausdorff groups. Lifting $\id_P$ along $\varepsilon_P$ shows that $P$ is a
retract of $FP$, and Proposition~\ref{ws-projective-characterization}
applies.
\end{proof}

Combining Corollary~\ref{ws-proj-free} with a theorem of Dudley, we recover
the following result of Nummela~\cite[Lemma~2.1]{Nummela73}, which by
Proposition~\ref{hausdorff-projectives} may be stated in terms of
$\ws$-projectivity. Recall that $\LCA$ denotes the category of locally
compact Hausdorff abelian groups (Section~\ref{cokernels}).

\begin{cor}\label{LCA-projectives}
A group $G\in\LCA$ is $\ws$-projective if and only if it is a discrete free
abelian group.
\end{cor}

\begin{proof}
Let $G$ be a free abelian group on a set $S$, with the discrete topology.
Regard $S_+=S\sqcup\{\ast\}$ as a discrete pointed space. Every pointed map
from $S_+$ and every homomorphism from a discrete group is continuous, so $G$
has the universal property of $F(S_+)$; hence $G\cong F(S_+)$ is
$\ws$-projective (Example~\ref{ffree}). Conversely, if $G$ is
$\ws$-projective, then $G$ is algebraically a free abelian group by
Corollary~\ref{ws-proj-free}. By a theorem of
Dudley~\cite[Corollary~2]{Dudley1961}, the only locally compact Hausdorff
group topology on a free abelian group is the discrete one (see
also~\cite[Lemma~2.1]{Nummela73}). Hence $G$ is discrete.
\end{proof}

\section{Weak-split extensions in $\TA$}\label{sec:wsext}

A short exact sequence in $\TA$
\[
\xymatrix{
0 \ar[r] & N \ar[r]^j & X \ar[r]^p & H \ar[r] & 0
}
\]
is called an \emph{extension of $N$ by $H$} if $p$ is a quotient map and
$(N,j)$ is the kernel of $p$. Equivalently, both $j$ and $p$ are relatively open
maps.

\begin{defi}\label{def:wses}
An extension as above is said to \emph{split weakly} if $p$ admits a pointed
continuous section ${\bf s}\colon H \to X$.
In this case, 
\[
E=(\xymatrix{ N \ar[r]^j & X \ar[r]^p & H })
\]
is called a \emph{weak-split extension}, or simply a \emph{$\ws$-extension}.
\end{defi}

\medskip

Weak splittings can be described equivalently in terms of retractions or
topological decompositions.

\begin{prop}\label{sectionretraction}
Let
\[
\xymatrix{
0 \ar[r] & N \ar[r]^j & X \ar[r]^p & H \ar[r] & 0
}
\]
be an extension in $\TA$.
The following are equivalent:
\begin{itemize}
\item[(i)] $p$ admits a pointed continuous section;
\item[(ii)] $j$ admits a pointed continuous retraction satisfying
${\bf r}(x+j(n))={\bf r}(x)+n$;
\item[(iii)] There exists a homeomorphism
${\boldsymbol{\varphi}}\colon X \to N \times H$
compatible with the extension data.
\end{itemize}
\end{prop}

\begin{proof}
See \cite[Lemma~5.1.5]{bello}.
\end{proof}

The notion of weak-split extension plays a central role throughout this paper, since it provides a natural class of extensions for which one can construct resolutions and derived functors in the category $\TA$.

\begin{obs}
In general, the homeomorphism in~(iii) need not be a topological group
isomorphism; it only encodes a topological splitting of the extension.
\end{obs}

\begin{obs}\label{homeomorphism} Suppose 
 $\xymatrix{ 0 \ar[r] & N \ar[r]^j & X \ar[r]^p & H \ar[r] & 0}$
 is an extension in $\TA$,  ${\bf{s}} \colon H \to X$ is a pointed section of $p$, and ${\bf{r}}\colon X \to N$ is a pointed retraction of $j$ such that $j{\bf{r}}+{\bf{s}}p=\id_X$. Then  ${\boldsymbol{\varphi}} \colon X \to N \times H$, 
$ {\boldsymbol{\varphi}} (x)= ({\bf{r}}(x), p(x))$, $x \in X$ is a homeomorphism and its inverse 
${\boldsymbol{\phi}} \colon  N \times H \to X$ is given ${\boldsymbol{\phi}} (n, h) = j(n)+ {\bf{s}}(h)$, $(n,h) \in N \times H$.

 \end{obs}
 
 \begin{obs}  Let $N, H$ be topological abelian groups. In general, an extension $0 \to N \to X \to H \to 0$ need not have a continuous pointed section, but under adequate  topological conditions on
 $N, H$, every extension is a weak-split extension. For example, If $N$ is $T_2$-compact  and $H$ is a zero-dimensional $k_\omega$-space, then every extension of the form $0 \to N \to X \to H \to 0$ admits a continuous pointed section, see (5.1.16) Corollary in \cite{bello}.
  
\end{obs}

\subsection{The exact structure of weak-split extensions}

We briefly recall the terminology of exact categories; see
\cite[Section~2]{Buhler2010}. Let $\mathcal C$ be an additive category. A
\emph{kernel--cokernel pair} is a sequence
$A'\xrightarrow{i}A\xrightarrow{p}A''$ in which $i$ is a kernel of $p$ and
$p$ is a cokernel of $i$. An \emph{exact structure} on $\mathcal C$ is a class
$\mathcal E$ of kernel--cokernel pairs, closed under isomorphisms, whose
elements are called \emph{conflations}; in a conflation $(i,p)$ the
morphism $i$ is called an \emph{admissible monomorphism} and $p$ an
\emph{admissible epimorphism}. The following axioms are required:
\begin{itemize}
\item[{[E0]}] identities are admissible monomorphisms, and
{[E0$^{\mathrm{op}}$]} identities are admissible epimorphisms;
\item[{[E1]}] admissible monomorphisms are closed under composition, and
{[E1$^{\mathrm{op}}$]} so are admissible epimorphisms;
\item[{[E2]}] the pushout of an admissible monomorphism along an arbitrary
morphism exists and is an admissible monomorphism, and
{[E2$^{\mathrm{op}}$]} the pullback of an admissible epimorphism along an
arbitrary morphism exists and is an admissible epimorphism.
\end{itemize}
An object $P$ is \emph{projective} if every morphism from $P$ lifts along
every admissible epimorphism, and the exact category has \emph{enough
projectives} if every object is the target of an admissible epimorphism with
projective source \cite[Definitions~11.1 and~11.9]{Buhler2010}.

In $\TA$, a kernel--cokernel pair $0\to N\xrightarrow{j}X\xrightarrow{p}H\to0$
is exactly an extension in the sense of Section~\ref{sec:wsext}: $p$ is a
surjective quotient homomorphism and $j$ is a topological embedding onto
$\Ker(p)$. For the class $\mathcal E_{\ws}$ of weak-split extensions, the
admissible epimorphisms are therefore the continuous surjective
homomorphisms admitting a pointed continuous section, that is, the
weak-split homomorphisms of Definition~\ref{WSprojective}. Note that such a
homomorphism $p$ is automatically a quotient map: if $p^{-1}(U)$ is open
and ${\bf t}$ is a continuous section, then $U={\bf t}^{-1}(p^{-1}(U))$ is
open. By Proposition~\ref{sectionretraction}, the admissible monomorphisms
are the topological embeddings $j\colon N\to X$ onto a subgroup for which
there is a pointed continuous map ${\bf r}\colon X\to N$ with
${\bf r}(x+j(n))={\bf r}(x)+n$, and the projective objects relative to
$\mathcal E_{\ws}$ are, by definition, the $\ws$-projective objects.

\begin{prop}\label{exact-structure}
The class $\mathcal E_{\ws}$ of weak-split extensions is an exact structure
on the additive category $\TA$ in the sense of
Quillen~\cite{Quillen1973} (see \cite[Definition~2.1]{Buhler2010}).
Moreover:
\begin{itemize}
\item[(i)] a kernel--cokernel pair $0\to N\xrightarrow{j}X\xrightarrow{p}H\to0$
in $\TA$ belongs to $\mathcal E_{\ws}$ if and only if
$\Hom_{\TA}(P,p)$ is surjective for every $\ws$-projective $P$
(cf.~\cite[Exercise~11.10]{Buhler2010});
\item[(ii)] the projective objects of the exact category
$(\TA,\mathcal E_{\ws})$ are precisely the $\ws$-projective objects, and
$(\TA,\mathcal E_{\ws})$ has enough projectives.
\end{itemize}
\end{prop}

\begin{proof}
$\mathcal E_{\ws}$ consists of kernel--cokernel pairs and is closed under
isomorphisms, and the identity of $0$ is both an admissible monomorphism and
an admissible epimorphism. We check the remaining axioms.

\emph{Admissible epimorphisms are closed under composition.} If $p\colon X\to
Y$ and $p'\colon Y\to Z$ have pointed continuous sections ${\bf s}$, ${\bf
s}'$, then ${\bf s}{\bf s}'$ is a pointed continuous section of $p'p$, which
is therefore a quotient map, hence the cokernel of its kernel.

\emph{Pullbacks of admissible epimorphisms.} Let $p\colon X\to Y$ be an
admissible epimorphism with section ${\bf s}$, and let $f\colon Y'\to Y$ be a
morphism. The pullback is $X'=\{(x,y')\in X\times Y'\mid p(x)=f(y')\}$ with
the subspace topology, and the projection $p'\colon X'\to Y'$ has the
pointed continuous section $y'\mapsto({\bf s}f(y'),y')$. Thus $p'$ is a
quotient map whose kernel $\Ker(p)\times\{0\}\cong\Ker(p)$ carries the
subspace topology, so $p'$ is an admissible epimorphism.

\emph{Admissible monomorphisms are closed under composition.} By
Proposition~\ref{sectionretraction}, an extension
$0\to N\xrightarrow{j}X\to H\to0$ is weak-split if and only if there is a
pointed continuous map ${\bf r}\colon X\to N$ with ${\bf r}(x+j(n))={\bf
r}(x)+n$. If $j_1\colon A\to B$ and $j_2\colon B\to C$ are admissible
monomorphisms with such retractions ${\bf r}_1,{\bf r}_2$, then $j_2j_1$ is
a topological embedding onto a subgroup, $C\to C/A$ is a quotient map with
kernel $A$, and ${\bf r}={\bf r}_1{\bf r}_2$ satisfies ${\bf r}(c+a)={\bf
r}_1({\bf r}_2(c)+a)={\bf r}(c)+a$. Hence $0\to A\to C\to C/A\to0$ is
weak-split.

\emph{Pushouts of admissible monomorphisms.} Let
$0\to A\xrightarrow{j}B\xrightarrow{p}H\to0$ be weak-split, with retraction
${\bf r}$ as above and section ${\bf s}$, and let $f\colon A\to A'$ be a
morphism. The pushout is $B'=(A'\oplus B)/D$, $D=\{(f(a),-j(a))\mid a\in
A\}$, with the quotient topology, and $j'(a')=[(a',0)]$. The continuous map
$(a',b)\mapsto a'+f({\bf r}(b))$ is constant on the cosets of $D$, because
${\bf r}(b-j(a))={\bf r}(b)-a$; hence it induces a pointed continuous map
${\bf r}'\colon B'\to A'$ with ${\bf r}'(x+j'(a'))={\bf r}'(x)+a'$ and
${\bf r}'j'=\id_{A'}$. In particular, $j'$ is a topological embedding. The
homomorphism $p'\colon B'\to H$, $p'[(a',b)]=p(b)$, is continuous, has
kernel $j'(A')$, and admits the pointed continuous section
$h\mapsto[(0,{\bf s}(h))]$; hence it is a quotient map and
$0\to A'\xrightarrow{j'}B'\xrightarrow{p'}H\to0$ is a weak-split extension.

(i) If $p$ is weak-split, $\Hom_{\TA}(P,p)$ is surjective by definition of
$\ws$-projectivity. Conversely, if $\Hom_{\TA}(FH,p)$ is surjective, choose
$\ell\colon FH\to X$ with $p\ell=\varepsilon_H$; then $\ell\boldsymbol\sigma_H$
is a pointed continuous section of $p$ (Example~\ref{example-F}).

(ii) The first assertion is the definition of $\ws$-projectivity; the
counits $\varepsilon_X\colon FX\to X$ are admissible epimorphisms with
$\ws$-projective domain (Examples~\ref{example-F} and~\ref{ffree}).
\end{proof}

\begin{obs}\label{exact-consequences}
By Proposition~\ref{exact-structure}, the relative homological algebra
developed below is an instance of homological algebra in an exact category
with enough projectives in the sense of \cite[Definitions~11.1
and~11.9]{Buhler2010} (see \cite{EilenbergMoore1965} for the relative point
of view). The comparison theorem and the horseshoe lemma are
\cite[Theorem~12.4, Corollary~12.5 and Theorem~12.8]{Buhler2010}, and the
construction of classical derived functors is outlined in
\cite[Remark~12.11]{Buhler2010}. The description of higher extension groups
by $n$-fold extensions goes back to Yoneda~\cite{Yoneda1960}, whose
quasi-abelian $S$-categories are precisely Quillen's exact categories
\cite[Introduction, Historical note]{Buhler2010}. In particular, the comparison theorem for
resolutions, the long exact sequences, the relative Schanuel lemma and the
Yoneda description of $\Ext^{n,\ws}_{\TA}$, together with its Baer sum, are
special cases of general results.
In this extended version we nevertheless give direct proofs adapted to the
topological setting.
\end{obs}

\subsection{Hausdorff quotients}

Non-Hausdorff groups are themselves weak-split extensions of a Hausdorff
group by a group with the trivial topology. For $X\in\TA$ let
\[
N_0(X)=\bigcap\{U\mid U \text{ is a neighbourhood of } 0\}=\overline{\{0\}},
\]
which is a subgroup with the trivial topology~\cite[Lemma~3]{ERA2026}, and
let $q_X\colon X\to HX=X/N_0(X)$ be the quotient morphism.

\begin{lem}\label{hausdorff-quotient}
Let $X\in\TA$.
\begin{itemize}
\item[(i)] $HX$ is Hausdorff, and every open set $U\subseteq X$ satisfies
$U=q_X^{-1}(q_X(U))$. Consequently, every pointed map
${\bf s}\colon HX\to X$ with $q_X{\bf s}=\id_{HX}$ is continuous, and
\[
0\longrightarrow N_0(X)\longrightarrow X\xrightarrow{\ q_X\ } HX\longrightarrow0
\]
is a weak-split extension.
\item[(ii)] If $0\to N\xrightarrow{j}X\xrightarrow{p}H\to0$ is an extension
with $N$ and $H$ Hausdorff, then $X$ is Hausdorff. In particular, for
Hausdorff $A$ and $B$, every (weak-split) extension of $B$ by $A$ lies in
$\HTA$.
\end{itemize}
\end{lem}

\begin{proof}
(i) Since $q_X^{-1}(0)=N_0(X)$ is closed, $\{0\}$ is closed in $HX$, and a
$T_1$ topological group is Hausdorff. If $U$ is open, $x\in U$ and
$n\in N_0(X)$, then $U-x$ is a neighbourhood of $0$, so $n\in U-x$; hence
$U+N_0(X)=U$, that is, $U=q_X^{-1}(q_X(U))$. For a pointed section
${\bf s}$ of $q_X$ we get ${\bf s}^{-1}(U)={\bf s}^{-1}(q_X^{-1}(q_X(U)))
=q_X(U)$, which is open because $q_X$ is open.

(ii) Continuous homomorphisms map closures of $\{0\}$ into closures of
$\{0\}$, so $p(N_0(X))\subseteq N_0(H)=0$, i.e.\ $N_0(X)\subseteq j(N)$.
Since $j$ is an embedding, $N_0(X)$ is contained in the closure of $\{0\}$
in $j(N)\cong N$, which is trivial. Hence $X$ is Hausdorff.
\end{proof}

By Lemma~\ref{hausdorff-quotient}(ii), $E^{\ws}_{\TA}(A,B)$ coincides with
the group of weak-split extensions of $B$ by $A$ computed in $\HTA$ whenever
$A$ and $B$ are Hausdorff.

\section{$\ws$-resolutions in $\TA$ and derived functors}\label{sec:resolutions}

Weak-split homomorphisms define a relative homological structure on $\TA$.
In this section we introduce $\ws$-resolutions and the associated derived
functors.

\subsection{Canonical $\ws$-resolution}

Let $X$ be a topological abelian group.
Set $F_0=FX$, $K_0=\Ker(\varepsilon_X)$, and denote by
$j_0\colon K_0 \to F_0$ the inclusion.
Then
\[
\xymatrix{
0 \ar[r] & K_0 \ar[r]^{j_0} &
F_0 \ar[r]^{\varepsilon_X} &
X \ar[r] & 0
}
\]
is a weak-split extension.

Iterating this construction yields a chain complex
\[
\xymatrix{
\cdots \ar[r]^{d_3} &
F_2 \ar[r]^{d_2} &
F_1 \ar[r]^{d_1} &
F_0 \ar[r]^{\varepsilon_X} &
X \ar[r] & 0 ,
}
\]
where each $F_q$ is $\ws$-projective and each short exact sequence
\[
0 \to K_q \to F_q \to K_{q-1} \to 0
\]
is weak-split.

\begin{defi}
The positive chain complex
\[
\xymatrix{
\cdots \ar[r] &
F_2 \ar[r] &
F_1 \ar[r] &
F_0 \ar[r] & 0
}
\]
is called the \emph{canonical $\ws$-resolution} of $X$ and is denoted
$\mathbf{F}X$.
\end{defi}

\subsection{General $\ws$-resolutions and projective dimension}

\begin{defi}
Let $X\in\TA$. An \emph{augmented $\ws$-projective resolution} of $X$ is an
augmented chain complex
\[
\mathbf P_a\colon
\cdots \longrightarrow P_2 \xrightarrow{d_2} P_1
\xrightarrow{d_1} P_0 \xrightarrow{\varepsilon} X
\longrightarrow 0
\]
such that every $P_q$ is $\ws$-projective and the following conditions hold.

Set
\[
K_0=\Ker(\varepsilon),
\qquad
K_q=\Ker(d_{q}) \quad (q\geq 1).
\]
Since $\varepsilon d_1=0$ and $d_{q}d_{q+1}=0$, the morphisms
$d_{q+1}\colon P_{q+1}\to P_q$ induce unique morphisms
\[
\overline{d}_{q+1}\colon P_{q+1}\longrightarrow K_q
\qquad (q\geq0).
\]
We require that
\[
0\longrightarrow K_0\longrightarrow P_0
\xrightarrow{\varepsilon}X\longrightarrow0
\]
and
\[
0\longrightarrow K_{q+1}\longrightarrow P_{q+1}
\xrightarrow{\overline{d}_{q+1}}K_q\longrightarrow0,
\qquad q\geq0,
\]
are weak-split extensions.
\end{defi}

\begin{obs} Every augmented $\ws$-projective resolution is exact. Indeed, for each $q\ge 0$, the weak-split extension \[ 0\to K_{q+1}\to P_{q+1}\to K_q\to0 \] implies that the induced morphism $\overline d_{q+1}\colon P_{q+1}\to K_q$ is surjective. Since \[ \operatorname{Im}(d_{q+1}) = \operatorname{Im}(K_q\hookrightarrow P_q) = K_q, \] it follows that \[ \operatorname{Im}(d_{q+1})=\ker(d_q). \] Hence the augmented complex is exact. \end{obs}

\begin{defi}
Let
\[
\mathbf P\colon
\cdots \longrightarrow P_2 \xrightarrow{d_2} P_1
\xrightarrow{d_1} P_0 \longrightarrow 0
\]
be a positive chain complex. We say that $\mathbf P$ is a
\emph{$\ws$-projective resolution} of $X$ if there exists an augmentation
\[
\varepsilon\colon P_0\longrightarrow X
\]
such that the augmented complex
\[
\mathbf P_a\colon
\cdots \longrightarrow P_2 \longrightarrow P_1
\longrightarrow P_0 \xrightarrow{\varepsilon} X
\longrightarrow0
\]
is an augmented $\ws$-projective resolution of $X$.
\end{defi}

\begin{teo}[Comparison theorem for $\ws$-resolutions]\label{homotopy-ws-resolutions}
Let $X\in\TA$, and let
\[
\mathbf P_a\longrightarrow X,
\qquad
\mathbf Q_a\longrightarrow X
\]
be augmented $\ws$-projective resolutions of $X$. Then there exist chain
maps
\[
f\colon \mathbf P\longrightarrow\mathbf Q,
\qquad
g\colon \mathbf Q\longrightarrow\mathbf P,
\]
lifting $\id_X$, such that
\[
gf\simeq \id_{\mathbf P}
\qquad\text{and}\qquad
fg\simeq \id_{\mathbf Q}.
\]
Consequently, $\mathbf P$ and $\mathbf Q$ have the same chain-homotopy
type.
\end{teo}

\begin{proof}
We prove more generally that, if $\varphi\colon X\to X'$ is a morphism,
$\mathbf P_a\to X$ is an augmented complex of $\ws$-projective objects
(not necessarily exact) and $\mathbf Q_a\to X'$ is an augmented
$\ws$-projective resolution, then there is a chain map
$f\colon\mathbf P\to\mathbf Q$ lifting $\varphi$, unique up to chain
homotopy. Denote by $K^{\mathbf Q}_q$ the kernels of $\mathbf Q_a$ as in the
definition, so that $\overline d_{q}\colon Q_{q}\to K^{\mathbf Q}_{q-1}$
(with $K^{\mathbf Q}_{-1}=X'$, $\overline d_0=\varepsilon'$) are weak-split
epimorphisms. We use repeatedly that a continuous homomorphism with values in
a subgroup is continuous as a map into that subgroup with the subspace
topology.

\emph{Existence.} Since $P_0$ is $\ws$-projective, $\varphi\varepsilon$ lifts
along $\varepsilon'$ to $f_0\colon P_0\to Q_0$. If $f_0,\dots,f_{q-1}$ have
been constructed, then $f_{q-1}d_q$ takes values in $K^{\mathbf Q}_{q-1}$,
because $d_{q-1}f_{q-1}d_q=f_{q-2}d_{q-1}d_q=0$ (respectively
$\varepsilon'f_0d_1=\varphi\varepsilon d_1=0$ if $q=1$). Since $P_q$ is
$\ws$-projective, $f_{q-1}d_q$ lifts along $\overline d_q$ to
$f_q\colon P_q\to Q_q$ with $d_qf_q=f_{q-1}d_q$.

\emph{Uniqueness up to homotopy.} Let $f,f'$ be two lifts and
$\delta=f-f'$. Then $\varepsilon'\delta_0=0$, so $\delta_0$ takes values in
$K^{\mathbf Q}_0$ and lifts along $\overline d_1$ to $h_0\colon P_0\to Q_1$
with $d_1h_0=\delta_0$. Inductively, if $h_{q-1}$ satisfies
$d_qh_{q-1}=\delta_{q-1}-h_{q-2}d_{q-1}$, then
$d_q(\delta_q-h_{q-1}d_q)=\delta_{q-1}d_q-(\delta_{q-1}-h_{q-2}d_{q-1})d_q=0$,
so $\delta_q-h_{q-1}d_q$ takes values in $K^{\mathbf Q}_q$ and lifts along
$\overline d_{q+1}$ to $h_q\colon P_q\to Q_{q+1}$. Hence
$\delta=dh+hd$.

Applying this with $\varphi=\id_X$ gives $f$ and $g$, and $gf$ and
$\id_{\mathbf P}$ (respectively $fg$ and $\id_{\mathbf Q}$) are two lifts of
$\id_X$, hence homotopic.
\end{proof}

\begin{defi} The $\ws$-projective dimension of $X$, denoted $\operatorname{pd}_{\ws}(X)$, is the smallest integer $n\ge 0$ for which there exists a $\ws$-projective resolution \[ 0\to P_n\to\cdots\to P_0\to X\to0. \] If no such integer exists, we put \[ \operatorname{pd}_{\ws}(X)=\infty. \] \end{defi}

To compare different $\ws$-projective resolutions we use a relative
version of a classical result of Schanuel, who found it in Kaplansky's
course on homological algebra at the University of Chicago in 1958
(see~\cite{Kaplansky1972}). For modules over a ring, Schanuel's lemma
states that if $0\to K\to P\to M\to0$ and
$0\to K'\to P'\to M\to0$ are short exact sequences with $P$ and $P'$
projective, then $K\oplus P'\cong K'\oplus P$; in particular, the kernel
in a projective presentation of $M$ is determined by $M$ up to projective
summands. In our setting, short exact sequences are replaced by weak-split
extensions and projective modules by $\ws$-projective objects, that is,
everything is taken relative to the class $\mathcal{WS}$; this explains the
name. The lemma holds in any exact category with enough projectives, and
we include the short proof in $\TA$ for completeness.

\begin{lem}[Relative Schanuel lemma]\label{schanuel}
Let
$0\to K\to P\xrightarrow{\varepsilon}X\to0$ and
$0\to K'\to P'\xrightarrow{\varepsilon'}X\to0$
be weak-split extensions with $P$ and $P'$ $\ws$-projective. Then
$K\oplus P'\cong K'\oplus P$ in $\TA$.
\end{lem}
\begin{proof}
Let $Z=\{(y,y')\in P\times P'\mid \varepsilon(y)=\varepsilon'(y')\}$ with the
subspace topology, and let $q'\colon Z\to P'$ be the second projection. Its
kernel is $\{(y,0)\mid \varepsilon(y)=0\}$, which is topologically
isomorphic to $K$. If $\mathbf s$ is a pointed continuous section of
$\varepsilon$, then $y'\mapsto(\mathbf s\varepsilon'(y'),y')$ is a pointed
continuous section of $q'$; hence $q'$ is a quotient map and
$0\to K\to Z\to P'\to0$ is a weak-split extension. Since $P'$ is
$\ws$-projective, there is a continuous homomorphism $t\colon P'\to Z$ with
$q't=\id_{P'}$, and $z\mapsto(z-tq'(z),q'(z))$ is a topological isomorphism
$Z\cong K\oplus P'$ with inverse $(k,y')\mapsto k+t(y')$. By symmetry,
$Z\cong K'\oplus P$.
\end{proof}

\begin{prop}\label{pd-characterization}
Let $X\in\TA$, let $n\ge0$, and let $K_{n-1}$ denote the $(n-1)$-st kernel
of the canonical $\ws$-resolution of $X$ (with $K_{-1}=X$). Then
$\pd_{\ws}(X)\le n$ if and only if $K_{n-1}$ is $\ws$-projective.
\end{prop}
\begin{proof}
If $K_{n-1}$ is $\ws$-projective, truncating the canonical resolution at $K_{n-1}$ gives
a $\ws$-projective resolution of length $n$.

Conversely, let $\mathbf P$ be a $\ws$-projective resolution of
length $n$ with kernels $L_q$. Finite direct sums of weak-split extensions
are weak-split. Applying Lemma~\ref{schanuel} inductively to the
extensions $0\to K_q\to F_q\oplus Q\to K_{q-1}\oplus Q\to0$ and
$0\to L_q\to P_q\oplus Q'\to L_{q-1}\oplus Q'\to0$, with suitable
$\ws$-projective $Q,Q'$, one obtains $K_{n-1}\oplus Q_1\cong L_{n-1}\oplus Q_2$
with $Q_1,Q_2$ $\ws$-projective. Since $L_{n-1}=P_n$ is $\ws$-projective,
$K_{n-1}$ is a retract of a $\ws$-projective object, hence
$\ws$-projective by Proposition~\ref{ws-projective-characterization}.

\end{proof}

\begin{obs}\label{pdim}
Let $X$ be a Hausdorff abelian $k_\omega$-group, let $FX$ be the Graev free topological abelian group on $X$, and let
\[
0\to K\to FX\xrightarrow{\ \varepsilon_X\ }X\to0
\]
be the canonical presentation. The inclusion of generators $X\to FX$ is a pointed continuous section of $\varepsilon_X$, so this extension is weak-split, and $FX$ is $\ws$-projective. The projective dimension considered by Nummela~\cite{Nummela73} and by Mack, Morris and Ordman~\cite{MackMorrisOrdman1973} is defined in the category $\HTA$ of Hausdorff topological abelian groups, relative to continuous epimorphisms admitting continuous sections, that is, relative to weak-split homomorphisms between Hausdorff groups. Our class $\mathcal{WS}$ is larger, since it also contains weak-split homomorphisms between non-Hausdorff groups. Nevertheless, for Hausdorff groups the two notions of projectivity coincide (Proposition~\ref{hausdorff-projectives}), and so do the two projective dimensions (Proposition~\ref{hausdorff-comparison}); see Section~\ref{sec:hausdorff-reduction}. In this setting, \cite[Corollary~3]{MackMorrisOrdman1973} (and, for compact $X$, \cite[Proposition~1.8]{Nummela73}) asserts that $K$ is a Graev free topological abelian group, hence $\ws$-projective, which would give
\[
\operatorname{pd}_{\ws}(X)\le 1
\qquad\text{for every abelian $k_\omega$-group $X$,}
\]
and, together with \cite[Lemma~2.1]{Nummela73}, $\operatorname{pd}_{\ws}(X)=1$ whenever moreover $X\in\LCA$ is not discrete (e.g.\ compact, or connected and locally compact)~\cite[Corollary~4]{MackMorrisOrdman1973}, \cite[Theorem~2.2]{Nummela73}.

We point out, however, that only the non-abelian version of this statement is actually proved in these papers: for a $k_\omega$-group $X$, if $\Gamma X$ denotes the Graev free (non-abelian) topological group on $X$, the kernel of the canonical morphism $\Gamma X\to X$ is a Graev free topological group \cite[Theorem~4]{MackMorrisOrdman1973}, \cite[Proposition~1.6]{Nummela73}. Its proof relies on the Schreier--Hall description of a free basis of a normal subgroup of a free group. The abelian versions are stated with the indication that the proof is analogous, but this analogy is not immediate: in $FX$ the elements $[x]+[y]-[x+y]$, $x,y\in X$, which generate $K$, do not form a free basis, since they satisfy the symmetry and cocycle relations. We therefore regard the inequality $\operatorname{pd}_{\ws}(X)\le 1$ for abelian $k_\omega$-groups as claimed in \cite{Nummela73,MackMorrisOrdman1973}, and we do not use it in the sequel.
\end{obs}

The existence of topological abelian groups with
$\operatorname{pd}_{\ws}(X)\ge2$ is the open problem stated in the
Introduction and discussed in Section~\ref{sec:further}. It goes back to
Nummela, who closed~\cite{Nummela73} by asking whether the projective
dimension, relative to continuous epimorphisms admitting continuous
sections, of every topological abelian group is at most one, and
conjectured that the answer is negative.

\subsection{Derived functors relative to $\ws$-resolutions}

Standard arguments from homological algebra (see for instance
\cite{Hilton-Stammbach}) show that $\ws$-resolutions enjoy the usual
uniqueness and comparison properties.

More precisely, if $f\colon X \to X'$ is a morphism in $\TA$ and
$\mathbf{P}$, $\mathbf{P}'$ are $\ws$-resolutions of $X$ and $X'$
respectively, then there exists a chain morphism
\[
{\bf f}\colon \mathbf{P}\longrightarrow \mathbf{P}'
\]
such that the induced morphism on zeroth homology satisfies
$H_0({\bf f})=f$. Moreover, any two such chain morphisms inducing $f$
on $H_0$ are chain homotopic. Consequently, any two $\ws$-resolutions
of a given object have the same homotopy type.

\medskip

Let $t\colon \TA \to \mathcal{A}$ be an additive functor, where
$\mathcal{A}$ is an abelian category.

\begin{itemize}
\item If $t$ is covariant, it induces a functor
\[
t\colon \ch(\TA)\longrightarrow \ch(\mathcal{A}) .
\]
\item If $t$ is contravariant, it induces a functor
\[
t\colon \ch(\TA)\longrightarrow \coch(\mathcal{A}) .
\]
\end{itemize}

When no confusion may arise, we use the same symbol $t$ for the induced
functor.

\medskip

Let $\mathbf{P}$ be a $\ws$-resolution of a topological abelian group $X$.
For $q\ge 0$, define
\[
H_q(t\mathbf{P})
=\Ker\bigl(t(d_q)\bigr)\big/\mathrm{Im}\bigl(t(d_{q+1})\bigr) .
\]
By the comparison theorem for $\ws$-resolutions, this homology object
depends only on $X$ and not on the chosen resolution, up to canonical
isomorphism.

\begin{defi}\label{derivedfunctors}
Let $t\colon \TA \to \mathcal{A}$ be an additive functor,  where
$\mathcal{A}$ is an abelian category.
\begin{itemize}
\item If $t$ is covariant, the $q$-th \emph{left derived functor} of $t$
(relative to $\ws$-resolutions) is defined by
\[
\mathbb{L}_q t(X)=H_q\bigl(t(\mathbf{F}X)\bigr),
\qquad q\ge 0 ,
\]
where $\mathbf{F}X$ denotes the canonical $\ws$-resolution of $X$.
\item If $t$ is contravariant, the $q$-th \emph{right derived functor} of $t$
is defined by
\[
\mathbb{R}^q t(X)=H^q\bigl(t(\mathbf{F}X)\bigr),
\qquad q\ge 0 .
\]
\end{itemize}
\end{defi}

By Theorem~\ref{homotopy-ws-resolutions}, if $\mathbf P$ is any $\ws$-projective resolution of $X$, then \[ H_q(t\mathbf P) \] is canonically independent of the chosen resolution. Consequently one may compute derived functors using any $\ws$-projective resolution.

\begin{obs}
If every extension in $\TA$ were weak-split and $\TA$ had enough
projective objects, these derived functors would coincide with the classical
ones. In general, they define a relative homological theory on $\TA$
associated with the class $\mathcal{WS}$. As usual, for a contravariant $t$
one has $\mathbb R^0t\cong t$ if and only if $t$ transforms weak-split
extensions into left exact sequences; this is the case for
$\Hom_{\TA}(-,Y)$, see Proposition~\ref{Ext0}.
\end{obs}

\section{$\Ext^{n,\ws}_{\TA}$-extension functors}\label{sec:Ext}

For a fixed object $Y\in\TA$, consider the contravariant additive functor
\[
\Hom_{\TA}(-,Y)\colon \TA \longrightarrow \A ,
\]
which assigns to a morphism $f\colon A\to B$ the induced homomorphism
\[
f^*=\Hom_{\TA}(f,Y)\colon \Hom_{\TA}(B,Y)\to\Hom_{\TA}(A,Y).
\]

\medskip

Let $X\in\TA$ and let
\[
\mathbf{P}\colon
\xymatrix{
\cdots \ar[r]^{d_3} &
P_2 \ar[r]^{d_2} &
P_1 \ar[r]^{d_1} &
P_0 \ar[r] & 0
}
\]
be a $\ws$-resolution of $X$.
Applying the functor $\Hom_{\TA}(-,Y)$ yields the cochain complex
\[
\xymatrix{
0 \ar[r] &
\Hom_{\TA}(P_0,Y)
\ar[r]^{d^1_{\TA}} &
\Hom_{\TA}(P_1,Y)
\ar[r]^{d^2_{\TA}} &
\Hom_{\TA}(P_2,Y)
\ar[r]^{d^3_{\TA}} &
\cdots ,
}
\]
where $d^q_{\TA}=\Hom_\TA(d_q,Y)=d_q^*$.

\begin{defi}\label{defExtTA}
For $n\ge 0$, the $n$-th $\ws$-\emph{extension functor} is defined by
\[
\Ext^{n,\ws}_{\TA}(X,Y)
=\Ker(d^{n+1}_{\TA})/\Ima(d^{n}_{\TA}).
\]
\end{defi}

By the comparison theorem for $\ws$-resolutions, the object
$\Ext^{n,\ws}_{\TA}(X,Y)$ depends only on $X$ and $Y$, up to canonical isomorphism.

\begin{prop}\label{Ext0}
For all $X,Y\in\TA$, there is a natural isomorphism
\[
\Ext^{0,\ws}_{\TA}(X,Y)\cong\Hom_{\TA}(X,Y).
\]
\end{prop}

\begin{proof}
Consider the canonical $\ws$-resolution of $X$ starting with
\[
0 \to K_0 \xrightarrow{j_0} F_0 \xrightarrow{\varepsilon_X} X \to 0 .\]

Since $\varepsilon_X$ admits a continuous section, the induced map \[ \varepsilon_X^*: \Hom_{\TA}(X,Y)\to\Hom_{\TA}(F_0,Y) \] is injective. Moreover, \[ \operatorname{Im}(\varepsilon_X^*) = \ker(j_0^*), \] whence \[ 0\to\Hom_{\TA}(X,Y) \to\Hom_{\TA}(F_0,Y) \to\Hom_{\TA}(K_0,Y) \] is exact. Here we use that $\varepsilon_X$ is a quotient map, so that a continuous homomorphism $FX\to Y$ vanishing on $K_0$ factors through a continuous homomorphism $X\to Y$.

\end{proof}

\begin{obs}\label{Ext-proj-vanish}
If $P$ is $\ws$-projective, then $0\to P\xrightarrow{\id}P\to0$ is a
$\ws$-projective resolution of $P$, and hence
$\Ext^{n,\ws}_{\TA}(P,Y)=0$ for all $n\ge1$ and all $Y\in\TA$.
\end{obs}

\subsection{Long exact sequence in the first variable}

The following result is the key step in constructing compatible $\ws$-resolutions from weak-split extensions.

\begin{prop}\label{kernel-weaksplit}
Let
\[
0 \longrightarrow X'
\xrightarrow{\alpha}
X
\xrightarrow{\beta}
X''
\longrightarrow 0
\]
be a weak-split extension in $\TA$.

Choose a pointed continuous section
\[
\mathbf{s}\colon X''\longrightarrow X
\]
of $\beta$, and let
\[
\mathbf r\colon X\longrightarrow X'
\]
be the associated pointed continuous retraction satisfying
\[
\alpha\mathbf r+\mathbf s\beta=\id_X.
\]

Consider the canonical weak-split extensions
\[
0\longrightarrow K'
\xrightarrow{j'}
FX'
\xrightarrow{\varepsilon'}
X'
\longrightarrow 0,
\]
and
\[
0\longrightarrow K''
\xrightarrow{j''}
FX''
\xrightarrow{\varepsilon''}
X''
\longrightarrow 0.
\]

Let
\[
\iota'\colon FX'\longrightarrow FX'\oplus FX'',
\qquad
\iota''\colon FX''\longrightarrow FX'\oplus FX''
\]
be the canonical coproduct inclusions, and let
\[
\pi'\colon FX'\oplus FX''\longrightarrow FX',
\qquad
\pi''\colon FX'\oplus FX''\longrightarrow FX''
\]
be the canonical projections.

Define $\bar\varepsilon\colon FX'\oplus FX''\to X$ as the unique
continuous homomorphism satisfying
\[
\bar\varepsilon\iota'=\alpha\varepsilon',
\qquad
\bar\varepsilon\iota''=\varepsilon_XF(\mathbf{s}),
\]
and let
\[
\kappa\colon K\longrightarrow FX'\oplus FX''
\]
be the kernel of $\bar\varepsilon$.

Then:

\begin{enumerate}
\item[(i)]
There is a weak-split extension
\[
0\longrightarrow K
\xrightarrow{\kappa}
FX'\oplus FX''
\xrightarrow{\bar\varepsilon}
X
\longrightarrow 0.
\]

\item[(ii)]
The morphism $\iota'j'\colon K'\to FX'\oplus FX''$ factors uniquely
through $\kappa$. Denote this factorization by
\[
\alpha'\colon K'\longrightarrow K,
\qquad
\kappa\alpha'=\iota'j'.
\]
Moreover, the morphism $\pi''\kappa\colon K\to FX''$ takes values in
$K''$. Hence there exists a unique morphism
\[
\beta'\colon K\longrightarrow K''
\]
such that
\[
j''\beta'=\pi''\kappa.
\]
These morphisms fit into a weak-split extension
\[
0\longrightarrow K'
\xrightarrow{\alpha'}
K
\xrightarrow{\beta'}
K''
\longrightarrow 0.
\]

\item[(iii)]
The object
\[
FX'\oplus FX''
\]
is $\ws$-projective.
\end{enumerate}

Consequently, every weak-split extension induces a weak-split extension
between the kernels of the corresponding canonical free presentations.
\end{prop}

\begin{proof}
Let
\[
\boldsymbol{\sigma}'\colon X'\longrightarrow FX',
\qquad
\boldsymbol{\sigma}''\colon X''\longrightarrow FX''
\]
denote the units of the corresponding free--forgetful adjunctions. Define
\[
S\colon X\longrightarrow FX'\oplus FX''
\]
by
\[
S=
\iota'\boldsymbol{\sigma}'\mathbf r
+
\iota''\boldsymbol{\sigma}''\beta.
\]
This is a pointed continuous map. Since
\[
\bar\varepsilon\iota'=\alpha\varepsilon',
\qquad
\bar\varepsilon\iota''=\varepsilon_XF(\mathbf{s}),
\]
we obtain
\[
\begin{aligned}
\bar\varepsilon S
&=
\alpha\varepsilon'\boldsymbol{\sigma}'\mathbf r
+
\varepsilon_XF(\mathbf{s})\boldsymbol{\sigma}''\beta\\
&=
\alpha\mathbf r+\mathbf{s}\beta\\
&=
\id_X.
\end{aligned}
\]
Here we have used the identity
\[
\varepsilon_XF(\mathbf{s})\boldsymbol{\sigma}''
=
\mathbf{s},
\]
which follows from the universal property of $FX''$, together with
\[
\varepsilon'\boldsymbol{\sigma}'=\id_{X'},
\qquad
\varepsilon''\boldsymbol{\sigma}''=\id_{X''}.
\]

Thus $\bar\varepsilon$ admits the pointed continuous section $S$. Moreover,
the map
\[
\Phi\colon K\times X\longrightarrow FX'\oplus FX'',
\qquad
\Phi(k,x)=\kappa(k)+S(x),
\]
is a homeomorphism, with inverse
\[
\Phi^{-1}(z)=
\bigl(z-S\bar\varepsilon(z),\bar\varepsilon(z)\bigr).
\]
Indeed, the first component of $\Phi^{-1}(z)$ belongs to $K$, since
\[
\bar\varepsilon\bigl(z-S\bar\varepsilon(z)\bigr)=0.
\]
Consequently, $\bar\varepsilon$ is a quotient homomorphism and
\[
0\longrightarrow K
\xrightarrow{\kappa}
FX'\oplus FX''
\xrightarrow{\bar\varepsilon}
X
\longrightarrow 0
\]
is a weak-split extension. This proves~(i).

Since $FX'$ and $FX''$ are $\ws$-projective, their finite biproduct
$FX'\oplus FX''$ is also $\ws$-projective. This proves~(iii).

We now prove~(ii), without using the Snake Lemma. First,
\[
\bar\varepsilon\iota'j'
=
\alpha\varepsilon'j'
=
0.
\]
Therefore, by the universal property of the kernel $\kappa$, there exists a
unique morphism
\[
\alpha'\colon K'\longrightarrow K
\]
such that
\[
\kappa\alpha'=\iota'j'.
\]

Next, observe that
\[
\beta\bar\varepsilon=\varepsilon''\pi''.
\]
Indeed, both morphisms agree after composition with $\iota'$ and with
$\iota''$. Hence
\[
\varepsilon''\pi''\kappa
=
\beta\bar\varepsilon\kappa
=
0.
\]
It follows that $\pi''\kappa$ takes values in $K''$, and therefore there is a
unique morphism
\[
\beta'\colon K\longrightarrow K''
\]
such that
\[
j''\beta'=\pi''\kappa.
\]

We claim that $\alpha'$ is the kernel of $\beta'$. Let
\[
h\colon T\longrightarrow K
\]
be a morphism such that $\beta'h=0$. Then
\[
\pi''\kappa h=j''\beta'h=0,
\]
and hence
\[
\kappa h=\iota'\pi'\kappa h.
\]
Moreover,
\[
\alpha\varepsilon'\pi'\kappa h
=
\bar\varepsilon\kappa h
=
0.
\]
Since $\alpha$ is a monomorphism, we have
\[
\varepsilon'\pi'\kappa h=0.
\]
Thus there exists a unique morphism
\[
\ell\colon T\longrightarrow K'
\]
such that
\[
j'\ell=\pi'\kappa h.
\]
Therefore
\[
\kappa\alpha'\ell
=
\iota'j'\ell
=
\iota'\pi'\kappa h
=
\kappa h.
\]
Since $\kappa$ is a monomorphism, it follows that
\[
\alpha'\ell=h.
\]
This proves that $\alpha'$ is the kernel of $\beta'$.

Finally, we construct a pointed continuous section of $\beta'$.
First note that $\mathbf r\alpha=\id_{X'}$. Indeed,
$\alpha\mathbf r\alpha=\alpha-\mathbf s\beta\alpha=\alpha$, because
$\mathbf s(0)=0$, and $\alpha$ is injective. Consider the pointed continuous
map
\[
\mathbf c=\varepsilon_XF(\mathbf s)j''\colon K''\longrightarrow X .
\]
The continuous homomorphisms $\beta\varepsilon_XF(\mathbf s)$ and
$\varepsilon''$ agree on the generators of $FX''$, since
$\beta\mathbf s=\id_{X''}$; hence $\beta\varepsilon_XF(\mathbf s)=\varepsilon''$
and $\beta\mathbf c=\varepsilon''j''=0$. Thus $\mathbf c$ takes values in
$\alpha(X')$, and therefore $\alpha\mathbf r\mathbf c=\mathbf c-\mathbf s\beta\mathbf c=\mathbf c$.

We stress that $\mathbf c$ is in general \emph{not} zero, because $\mathbf s$
is not a homomorphism: for $x,y\in X''$ the element
$b=[x]+[y]-[x+y]$ lies in $K''$ and
\[
\mathbf c(b)=\mathbf s(x)+\mathbf s(y)-\mathbf s(x+y)
\]
is the factor set of the given extension associated with $\mathbf s$. In
particular, $\iota''j''$ does not factor through $\kappa$ in general, and the
sequence below need not split.

Define a pointed continuous map
\[
\mathbf T'\colon K''\longrightarrow FX'\oplus FX'',
\qquad
\mathbf T'(b)=-\iota'\boldsymbol\sigma'\mathbf r\mathbf c(b)+\iota''j''(b).
\]
Then
\[
\bar\varepsilon\mathbf T'(b)
=-\alpha\varepsilon'\boldsymbol\sigma'\mathbf r\mathbf c(b)+\varepsilon_XF(\mathbf s)j''(b)
=-\alpha\mathbf r\mathbf c(b)+\mathbf c(b)=0 .
\]
Since $K$ carries the subspace topology, $\mathbf T'$ induces a pointed
continuous map $\mathbf T\colon K''\to K$ with $\kappa\mathbf T=\mathbf T'$.
Moreover,
\[
j''\beta'\mathbf T=\pi''\kappa\mathbf T=\pi''\mathbf T'=j'',
\]
and since $j''$ is a monomorphism, $\beta'\mathbf T=\id_{K''}$. Hence
$\beta'$ is surjective and admits a pointed continuous section; in
particular, $\beta'$ is a quotient homomorphism. Together with the fact that
$\alpha'$ is the kernel of $\beta'$, this shows that
\[
0\longrightarrow K'
\xrightarrow{\alpha'}
K
\xrightarrow{\beta'}
K''
\longrightarrow 0
\]
is a weak-split extension. This proves~(ii).
\end{proof}

\begin{prop}\label{weaksplit}
Let
\[
\xymatrix{
0 \ar[r] &
X' \ar[r]^{\alpha} &
X \ar[r]^{\beta} &
X'' \ar[r] &
0
}
\]
be a weak-split extension in $\TA$.
Then there exists a $\ws$-resolution $\mathbf{F}$ of $X$ fitting into a
degreewise split short exact sequence of complexes
\[
0 \longrightarrow \mathbf{F}'
\longrightarrow \mathbf{F}
\longrightarrow \mathbf{F}''
\longrightarrow 0,
\]
where $\mathbf{F}'$ and $\mathbf{F}''$ are $\ws$-resolutions of
$X'$ and $X''$, respectively.
\end{prop}

\begin{proof}
We construct the resolutions inductively from the canonical free
presentations.

By Proposition~\ref{kernel-weaksplit}, there exists a commutative diagram
with exact rows
\[
\xymatrix{
0 \ar[r] &
K' \ar[r] \ar[d] &
FX' \ar[r] \ar[d] &
X' \ar[r] \ar[d] &
0\\
0 \ar[r] &
K \ar[r] \ar[d] &
FX'\oplus FX'' \ar[r] \ar[d] &
X \ar[r] \ar[d] &
0\\
0 \ar[r] &
K'' \ar[r] &
FX'' \ar[r] &
X'' \ar[r] &
0,
}
\]
where the middle row and the induced row
\[
0\longrightarrow K'
\longrightarrow K
\longrightarrow K''
\longrightarrow 0
\]
are weak-split extensions.

Since \(FX'\), \(FX''\), and \(FX'\oplus FX''\) are
\(\ws\)-projective, the first step of the desired resolutions is obtained.

Applying Proposition~\ref{kernel-weaksplit} to the weak-split extension
\[
0\longrightarrow K'
\longrightarrow K
\longrightarrow K''
\longrightarrow 0
\]
and iterating this construction inductively, we obtain
\(\ws\)-projective resolutions
\[
\mathbf F' \to X',
\qquad
\mathbf F \to X,
\qquad
\mathbf F'' \to X'',
\]
such that for every degree \(n\ge 0\) there is a split exact sequence
\[
0\longrightarrow F'_n
\longrightarrow F_n
\longrightarrow F''_n
\longrightarrow 0.
\]

Therefore the resolutions fit into a degreewise split short exact
sequence of complexes
\[
0\longrightarrow \mathbf F'
\longrightarrow \mathbf F
\longrightarrow \mathbf F''
\longrightarrow 0.
\]
\end{proof}

\begin{teo}[Long exact sequence for weak-split extensions]\label{weses}
Let
\[
\xymatrix{
0 \ar[r] &
X' \ar[r]^{\alpha} &
X \ar[r]^{\beta} &
X'' \ar[r] &
0
}
\]
be a weak-split extension in $\TA$.
Then there exists a natural long exact sequence
\[
\cdots \longrightarrow
\Ext^{q,\ws}_{\TA}(X'',B)
\xrightarrow{\beta^*}
\Ext^{q,\ws}_{\TA}(X,B)
\xrightarrow{\alpha^*}
\Ext^{q,\ws}_{\TA}(X',B)
\]
\[
\xrightarrow{\delta_q}
\Ext^{q+1,\ws}_{\TA}(X'',B)
\longrightarrow
\cdots .
\]
\end{teo}

\begin{proof}
By Proposition~\ref{weaksplit}, there exist $\ws$-resolutions
\[
\mathbf F' \to X',
\qquad
\mathbf F \to X,
\qquad
\mathbf F'' \to X''
\]
fitting into a degreewise split short exact sequence of complexes
\[
0\longrightarrow \mathbf F'
\longrightarrow \mathbf F
\longrightarrow \mathbf F''
\longrightarrow 0.
\]

Applying the contravariant functor
\[
\Hom_{\TA}(-,B)
\]
yields a short exact sequence of cochain complexes
\[
0\longrightarrow
\Hom_{\TA}(\mathbf F'',B)
\longrightarrow
\Hom_{\TA}(\mathbf F,B)
\longrightarrow
\Hom_{\TA}(\mathbf F',B)
\longrightarrow 0.
\]

Since the original sequence is split in each degree, exactness is
preserved after applying \(\Hom_{\TA}(-,B)\).

The associated long exact sequence in cohomology therefore gives
\[
\cdots \longrightarrow
H^q\!\bigl(\Hom_{\TA}(\mathbf F'',B)\bigr)
\longrightarrow
H^q\!\bigl(\Hom_{\TA}(\mathbf F,B)\bigr)
\longrightarrow
H^q\!\bigl(\Hom_{\TA}(\mathbf F',B)\bigr)
\]
\[
\longrightarrow
H^{q+1}\!\bigl(\Hom_{\TA}(\mathbf F'',B)\bigr)
\longrightarrow \cdots .
\]

By definition of the relative derived functors,
\[
\Ext^{q,\ws}_{\TA}(X,B)
=
H^q\!\bigl(\Hom_{\TA}(\mathbf F,B)\bigr),
\]
and similarly for \(X'\) and \(X''\). Replacing these cohomology groups
by the corresponding \(\Ext^{\,q,\ws}\)-groups yields the claimed
natural long exact sequence.

Naturality follows from the functoriality of the construction in Proposition~\ref{weaksplit} together with the naturality of the connecting morphism in the long exact cohomology sequence.
\end{proof}

\subsection{Long exact sequence in the second variable} We now show that the relative extension functors $\Ext_{\TA}^{n,\ws}(X,-)$ also satisfy a long exact sequence with respect to weak-split extensions in the second variable. \begin{prop}\label{Hom-exact-second} Let $P$ be a $\ws$-projective object and let \[ 0\longrightarrow Y' \xrightarrow{\alpha} Y \xrightarrow{\beta} Y'' \longrightarrow 0 \] be a weak-split extension in $\TA$. Then the induced sequence \[ 0\longrightarrow \Hom_{\TA}(P,Y') \xrightarrow{\alpha_*} \Hom_{\TA}(P,Y) \xrightarrow{\beta_*} \Hom_{\TA}(P,Y'') \longrightarrow0 \] is exact. \end{prop} \begin{proof} Since $\alpha$ is the kernel of $\beta$, the sequence is exact at $\Hom_{\TA}(P,Y')$ and at $\Hom_{\TA}(P,Y)$. It remains to prove that $\beta_*$ is surjective. Let \[ f\colon P\longrightarrow Y'' \] be a morphism in $\TA$. Since $P$ is $\ws$-projective and $\beta$ is a weak-split epimorphism, there exists a morphism \[ g\colon P\longrightarrow Y \] such that \[ \beta g=f. \] Hence $f=\beta_*(g)$, showing that $\beta_*$ is surjective. Therefore the sequence is exact. \end{proof} 

\begin{teo}\label{Ext-second-variable} Let \[ 0\longrightarrow Y' \xrightarrow{\alpha} Y \xrightarrow{\beta} Y'' \longrightarrow0 \] be a weak-split extension in $\TA$. Then, for every $X\in\TA$, there exists a natural long exact sequence
\[
0\to\Hom_{\TA}(X,Y')\to\Hom_{\TA}(X,Y)\to\Hom_{\TA}(X,Y'')
\xrightarrow{\delta_0}\Ext_{\TA}^{1,\ws}(X,Y')\to\cdots
\]
\[
\cdots\to\Ext_{\TA}^{q,\ws}(X,Y')\xrightarrow{\alpha_*}\Ext_{\TA}^{q,\ws}(X,Y)
\xrightarrow{\beta_*}\Ext_{\TA}^{q,\ws}(X,Y'')
\]
\[
\xrightarrow{\delta_q}\Ext_{\TA}^{q+1,\ws}(X,Y')\to\cdots .
\]
\end{teo}

 \begin{proof} Let \[ \mathbf P\longrightarrow X \] be a $\ws$-projective resolution of $X$. Since every term $P_n$ is $\ws$-projective, Proposition \ref{Hom-exact-second} implies that, for every $n\ge0$, the sequence \[ 0\longrightarrow \Hom_{\TA}(P_n,Y') \longrightarrow \Hom_{\TA}(P_n,Y) \longrightarrow \Hom_{\TA}(P_n,Y'') \longrightarrow0 \] is exact. Therefore we obtain a short exact sequence of cochain complexes \[ 0\longrightarrow \Hom_{\TA}(\mathbf P,Y') \longrightarrow \Hom_{\TA}(\mathbf P,Y) \longrightarrow \Hom_{\TA}(\mathbf P,Y'') \longrightarrow0. \] The associated long exact sequence in cohomology yields \[ \cdots\longrightarrow H^q\!\bigl(\Hom_{\TA}(\mathbf P,Y')\bigr) \longrightarrow H^q\!\bigl(\Hom_{\TA}(\mathbf P,Y)\bigr) \longrightarrow H^q\!\bigl(\Hom_{\TA}(\mathbf P,Y'')\bigr) \] \[ \longrightarrow H^{q+1}\!\bigl(\Hom_{\TA}(\mathbf P,Y')\bigr) \longrightarrow\cdots. \] By Definition~\ref{defExtTA}, \[ H^q\!\bigl(\Hom_{\TA}(\mathbf P,Y)\bigr) = \Ext_{\TA}^{q,\ws}(X,Y), \] and similarly for $Y'$ and $Y''$. Substituting these identifications into the above sequence gives the required long exact sequence. The naturality follows from the naturality of the connecting morphism in cohomology. \end{proof} 

\begin{obs} Theorems~\ref{weses} and \ref{Ext-second-variable} show that $\Ext_{\TA}^{*,\ws}$ is a cohomological $\delta$-functor in each variable with respect to weak-split extensions. Moreover,  the groups $\Ext_{\TA}^{n,\ws}$ are precisely the right derived functors of the contravariant functor $\Hom_{\TA}(-,Y)$ computed relative to the projective class determined by weak-split extensions. \end{obs}

\section{$\Ext^{1,\ws}_{\TA}$ and weak-split extensions}\label{sec:wses}

Consider the canonical weak-split extension
\[
\xymatrix{
0 \ar[r] &
K \ar[r]^j &
FA \ar[r]^{\varepsilon} &
A \ar[r] & 0 .
}
\]

Applying Theorem~\ref{weses} to this extension, we obtain the exact sequence
\[
0\to \Hom_{\TA}(A,B)
\to \Hom_{\TA}(FA,B)
\xrightarrow{\,j^*\,}
\Hom_{\TA}(K,B)
\longrightarrow
\Ext^{1,\ws}_{\TA}(A,B)
\to 0 ,
\]
where
\[
j^*(h)=h\circ j .
\]

Consequently,
\[
\Ext^{1,\ws}_{\TA}(A,B)
\cong
\mathrm{Coker}(j^*).
\]

The purpose of this section is to identify this cokernel with the set of
equivalence classes of weak-split extensions of $B$ by $A$.

\medskip

We define $E_{\TA}^{\ws}(A,B)$ to be the set of weak-split extensions
\[
\xymatrix{
0 \ar[r] &
B \ar[r]^{\alpha} &
X \ar[r]^{\beta} &
A \ar[r] & 0
}
\]
modulo equivalence, where two such extensions
\[
(B \xrightarrow{\alpha} X \xrightarrow{\beta} A)
\qquad\text{and}\qquad
(B \xrightarrow{\alpha'} X' \xrightarrow{\beta'} A)
\]
are said to be equivalent if there exists a continuous homomorphism
$\theta\colon X \to X'$ such that the following diagram commutes:
\[
\xymatrix{
B \ar[r]^{\alpha} \ar[d]_{\id_B} &
X \ar[r]^{\beta} \ar[d]^{\theta} &
A \ar[d]^{\id_A} \\
B \ar[r]^{\alpha'} &
X' \ar[r]^{\beta'} &
A
}
\]

\begin{lem}\label{equivws}
Let $E=(B \xrightarrow{\alpha} X \xrightarrow{\beta} A)$ and
$E'=(B \xrightarrow{\alpha'} X' \xrightarrow{\beta'} A)$ be extensions, and
suppose that $\theta$ is a continuous homomorphism which fits into the diagram above.
\begin{itemize}
\item[(i)]
If $E$ is weak-split with pointed continuous section
${\bf s}\colon A \to X$, 
then $E'$ is weak-split with pointed section
${\bf s}'=\theta{\bf s}$.

\item[(ii)]
If $E$ is weak-split,
then $\theta$ is a homeomorphism.
\end{itemize}
\end{lem}

\begin{proof}
(i) Since $\beta'\theta{\bf s}=\beta{\bf s}=\id_A$, the map
${\bf s}'=\theta{\bf s}$ is a pointed continuous section of $\beta'$.

(ii) By Remark~\ref{homeomorphism}, both $X$ and $X'$ are canonically
homeomorphic to $B\times A$ via
\[
x \longmapsto (\mathbf{r}(x),\beta(x)),
\qquad
x' \longmapsto (\mathbf{r}'(x'),\beta'(x')) .
\]
More concretely, by~(i) $E'$ is weak-split with section
$\mathbf s'=\theta\mathbf s$; let $\mathbf r'$ be the associated retraction,
so that $\alpha'\mathbf r'+\mathbf s'\beta'=\id_{X'}$. Then $\theta$ is
bijective (five lemma in $\A$), and its inverse is the continuous map
\[
\theta^{-1}(x')=\alpha\mathbf r'(x')+\mathbf s\beta'(x'),
\]
since $\theta(\alpha\mathbf r'(x')+\mathbf s\beta'(x'))=\alpha'\mathbf r'(x')+\mathbf s'\beta'(x')=x'$.
Hence $\theta$ is a homeomorphism.
\end{proof}

In particular, the above notion indeed defines an equivalence relation on the class of weak-split extensions of $B$ by $A$.

\medskip

We now identify $\Ext^{1,\ws}_{\TA}(A,B)$ with the group of weak-split
extensions of $B$ by $A$ studied in~\cite{ERA2026}. This is the case $n=1$
of the Yoneda description of the higher groups $\Ext^{n,\ws}_{\TA}$ given in
Section~\ref{sec:yoneda}, whose proof does not depend on the present
section. We state it separately because it is the case used most often
below, and because it makes explicit how a morphism $K\to B$ produces a
weak-split extension.

\begin{teo}[Classification of weak-split extensions]\label{mth}
For all $A,B \in \TA$, the assignment sending $v\colon K\to B$ to the
pushout of $j$ along $v$ induces a natural bijection
\[
\Ext^{1,\ws}_{\TA}(A,B)\;\cong\;E_{\TA}^{\ws}(A,B),
\]
which is an isomorphism of abelian groups when $E_{\TA}^{\ws}(A,B)$ is
endowed with the Baer sum (Corollary~\ref{Baer-sum}).
\end{teo}

\begin{proof} 

\noindent\emph{Step 1. From morphisms $K\to B$ to weak-split extensions.}

Given a morphism $v\colon K \to B$, form the pushout diagram with its corresponding cokernels:
\[
\xymatrix{
K \ar[r]^v \ar[d]_j &
B \ar[d]^{\alpha} \\
FA \ar[r]^u \ar[d]_{\varepsilon} &
X \ar[d]^{\beta} \\
A \ar[r]^{\id_A} &
A .
}
\]
This yields an extension
\[
\xymatrix{
0 \ar[r] &
B \ar[r]^{\alpha} &
X \ar[r]^{\beta} &
A \ar[r] & 0 .
}
\]
Explicitly, $X=(B\oplus FA)/\{(v(k),-j(k))\mid k\in K\}$ with the quotient
topology, $\alpha(b)=[b,0]$, $u(y)=[0,y]$ and $\beta[b,y]=\varepsilon(y)$.
Algebraically, $\alpha$ is injective and $\alpha(B)=\Ker(\beta)$. In
$\TA$ a pushout along a topological embedding need not be a topological
embedding; here we use that $j$ is weak-split. Let $\mathbf r\colon FA\to K$
be a pointed continuous retraction of $j$ with
$\mathbf r(y+j(k))=\mathbf r(y)+k$ (Proposition~\ref{sectionretraction}).
The continuous map $B\oplus FA\to B$, $(b,y)\mapsto b+v\mathbf r(y)$, is
constant on the cosets of $\{(v(k),-j(k))\}$, since
$b+v(k)+v\mathbf r(y-j(k))=b+v\mathbf r(y)$. As the quotient map
$B\oplus FA\to X$ is open, it induces a continuous map
$\boldsymbol\rho\colon X\to B$ with $\boldsymbol\rho\alpha=\id_B$. Hence
$\alpha$ is a topological embedding onto $\Ker(\beta)$.

Since $\beta u=\varepsilon$ and $\varepsilon$ admits the pointed continuous
section $\boldsymbol{\sigma}$, the composite $u\boldsymbol{\sigma}$ is a
pointed continuous section of $\beta$. In particular, $\beta$ is a quotient
map, and the resulting extension is weak-split.

\medskip

\noindent\emph{Step 2. Dependence only on the cokernel class.}
Let $v_0,v_1\colon K\to B$, and suppose that there is a continuous
homomorphism $V\colon FA\to B$ with $Vj=v_1-v_0$. For $i=0,1$, let
\[
\xymatrix{
K \ar[r]^{v_i} \ar[d]_j & B \ar[d]^{\alpha_i} \\
FA \ar[r]^{u_i} \ar[d]_{\varepsilon} & X_i \ar[d]^{\beta_i} \\
A \ar[r]^{\id_A} & A
}
\]
be the corresponding pushouts and extensions, as in Step~1. The continuous
homomorphisms $u_0+\alpha_0V\colon FA\to X_0$ and $\alpha_0\colon B\to X_0$
satisfy
\[
(u_0+\alpha_0V)j=\alpha_0v_0+\alpha_0(v_1-v_0)=\alpha_0v_1 .
\]
By the universal property of the pushout $X_1$, there is a unique continuous
homomorphism $\theta\colon X_1\to X_0$ with $\theta\alpha_1=\alpha_0$ and
$\theta u_1=u_0+\alpha_0V$. Moreover,
$\beta_0\theta\alpha_1=\beta_0\alpha_0=0=\beta_1\alpha_1$ and
$\beta_0\theta u_1=\beta_0u_0+\beta_0\alpha_0V=\varepsilon=\beta_1u_1$, so
that $\beta_0\theta=\beta_1$, again by the universal property of the
pushout. Hence $\theta$ is a morphism of extensions inducing the identity on
$B$ and on $A$, and the extensions $E(v_0)$ and $E(v_1)$ are equivalent.

Consequently, the equivalence class of $E(v)$ depends only on the class of
$v$ modulo $\Ima(j^*)$, and the assignment $v\mapsto[E(v)]$ induces a
well-defined map
\[
\Coker(j^*)=\Hom_{\TA}(K,B)/\Ima(j^*)\longrightarrow E^{\ws}_{\TA}(A,B).
\]

Conversely, let
\[
E=
\left(
0\longrightarrow B
\xrightarrow{\alpha}
X
\xrightarrow{\beta}
A
\longrightarrow 0
\right)
\]
be a weak-split extension. Choose a pointed continuous section
\[
\mathbf{s}\colon A\longrightarrow X
\]
of $\beta$.

Consider the canonical weak-split extension
\[
0\longrightarrow K
\xrightarrow{j}
FA
\xrightarrow{\varepsilon_A}
A
\longrightarrow 0,
\]
and let
\[
\boldsymbol{\sigma}_A\colon A\longrightarrow FA
\]
be the unit of the adjunction. Thus,
\[
\varepsilon_A\boldsymbol{\sigma}_A=\id_A.
\]

Since $\mathbf{s}\colon A\to X$ is a pointed continuous map, the universal
property of $FA$ yields a unique continuous homomorphism
\[
u\colon FA\longrightarrow X
\]
such that
\[
u\boldsymbol{\sigma}_A=\mathbf{s}.
\]
Consequently,
\[
\beta u\boldsymbol{\sigma}_A
=
\beta\mathbf{s}
=
\id_A
=
\varepsilon_A\boldsymbol{\sigma}_A.
\]
Since $\beta u$ and $\varepsilon_A$ are continuous homomorphisms from $FA$
to $A$ which agree on the free generators, the universal property of $FA$
implies that
\[
\beta u=\varepsilon_A.
\]

It follows that
\[
\beta uj=\varepsilon_Aj=0.
\]
Since $\alpha\colon B\to X$ is the kernel of $\beta$, there exists a unique
continuous homomorphism
\[
v\colon K\longrightarrow B
\]
such that
\[
\alpha v=uj.
\]

We therefore obtain a commutative diagram
\[
\xymatrix{
0 \ar[r] &
K \ar[r]^j \ar[d]^v &
FA \ar[r]^{\varepsilon_A} \ar[d]^u &
A \ar[r] \ar[d]^{\id_A} &
0 \\
0 \ar[r] &
B \ar[r]^\alpha &
X \ar[r]^\beta &
A \ar[r] &
0 .
}
\]

Let
\[
\xymatrix{
K \ar[r]^v \ar[d]_j &
B \ar[d]^{\iota_B} \\
FA \ar[r]_{\iota_{FA}} &
P_v
}
\]
be the pushout of $j$ along $v$. By the construction in Step~1, it gives a
weak-split extension
\[
E(v)=
\left(
B
\xrightarrow{\iota_B}
P_v
\xrightarrow{\pi_v}
A
\right).
\]
The commutative square above induces a unique continuous homomorphism
\[
\theta\colon P_v\longrightarrow X
\]
such that
\[
\theta\iota_{FA}=u,
\qquad
\theta\iota_B=\alpha.
\]
Moreover,
\[
\beta\theta\iota_{FA}
=
\beta u
=
\varepsilon_A
=
\pi_v\iota_{FA},
\]
and
\[
\beta\theta\iota_B
=
\beta\alpha
=
0
=
\pi_v\iota_B.
\]
Hence
\[
\beta\theta=\pi_v.
\]
Thus $\theta$ is a morphism of extensions from $E(v)$ to $E$. Since both
extensions are weak-split, Lemma~\ref{equivws} implies that $\theta$ is a
topological group isomorphism. Therefore,
\[
[E(v)]=[E]
\]
in $E_{\TA}^{\ws}(A,B)$.

Finally, suppose that $u_0,u_1\colon FA\to X$ are two continuous
homomorphisms satisfying
\[
\beta u_0=\varepsilon_A=\beta u_1.
\]
Then
\[
\beta(u_1-u_0)=0.
\]
Since $\alpha$ is the kernel of $\beta$, there exists a unique continuous
homomorphism
\[
h\colon FA\longrightarrow B
\]
such that
\[
\alpha h=u_1-u_0.
\]
Let $v_0,v_1\colon K\to B$ be the morphisms determined by
\[
\alpha v_i=u_i j,
\qquad i=0,1.
\]
Then
\[
\alpha hj
=
(u_1-u_0)j
=
\alpha(v_1-v_0).
\]
Since $\alpha$ is a monomorphism, it follows that
\[
hj=v_1-v_0.
\]
Therefore, $v_0$ and $v_1$ define the same class in
\[
\operatorname{Coker}(j^*)
=
\Hom_{\TA}(K,B)\big/\operatorname{Im}(j^*).
\]

This also proves that the class $[v]$ is independent of the choice of the
section $\mathbf{s}$ and of the associated homomorphism $u$.

\medskip

\medskip

\noindent\emph{Injectivity.} Suppose that $v_0,v_1\colon K\to B$ give
equivalent extensions, via a morphism of extensions
$\theta\colon P_{v_0}\to P_{v_1}$. Then $\theta\iota^{0}_{FA}$ and
$\iota^{1}_{FA}$ are continuous homomorphisms $FA\to P_{v_1}$ lifting
$\varepsilon_A$, and the morphisms $K\to B$ they determine are $v_0$ and
$v_1$, respectively, because
$\theta\iota^0_{FA}j=\theta\iota^0_Bv_0=\iota^1_Bv_0$. By the preceding
paragraph, $v_1-v_0\in\Ima(j^*)$. Hence the map
$\Coker(j^*)\to E^{\ws}_{\TA}(A,B)$ is injective; surjectivity was proved
above.
Naturality, and the compatibility with the Baer sum, are proved for all
$n\geq1$ in Theorem~\ref{higher-yoneda} and Corollary~\ref{Baer-sum} below.

Therefore the assignment $v\mapsto[P_v]$ induces a bijection
$\Coker(j^*)\cong E^{\ws}_{\TA}(A,B)$, and since
$\Coker(j^*)\cong\Ext^{1,\ws}_{\TA}(A,B)$, as shown at the beginning of this
section, we obtain $E^{\ws}_{\TA}(A,B)\cong\Ext^{1,\ws}_{\TA}(A,B)$.
\end{proof}

\begin{obs}
The direct proof above makes explicit the pushout construction underlying
the bijection. Theorem~\ref{mth} is also the case $n=1$ of
Theorem~\ref{higher-yoneda}, and the compatibility with the Baer sum is the
case $n=1$ of Corollary~\ref{Baer-sum}.
\end{obs}

\begin{cor}\label{pd-Ext}
Let $X\in\TA$ and $n\ge0$. Then $\pd_{\ws}(X)\le n$ if and only if
$\Ext^{n+1,\ws}_{\TA}(X,B)=0$ for every $B\in\TA$.
\end{cor}
\begin{proof}
By Proposition~\ref{pd-characterization}, it suffices to show that
$K_{n-1}$ is $\ws$-projective if and only if
$\Ext^{n+1,\ws}_{\TA}(X,-)=0$. By Theorem~\ref{weses} applied to
$0\to K_q\to F_q\to K_{q-1}\to0$ and Remark~\ref{Ext-proj-vanish}, one has
$\Ext^{m+1,\ws}_{\TA}(K_{q-1},B)\cong\Ext^{m,\ws}_{\TA}(K_q,B)$ for
$m\ge1$, so that
$\Ext^{n+1,\ws}_{\TA}(X,B)\cong\Ext^{1,\ws}_{\TA}(K_{n-1},B)$. If
$K_{n-1}$ is $\ws$-projective, this group vanishes. Conversely, if it
vanishes for $B=K_n$, then by Theorem~\ref{mth} the weak-split extension
$0\to K_n\to F_n\to K_{n-1}\to0$ is equivalent to the trivial extension
$K_n\to K_n\oplus K_{n-1}\to K_{n-1}$. Hence $F_n\to K_{n-1}$ has a
continuous homomorphic section, and $K_{n-1}$ is a retract of $F_n$.
\end{proof}

\section{Hausdorff and non-Hausdorff groups}\label{sec:hausdorff-reduction}

The class $\mathcal{WS}$ contains weak-split homomorphisms between
non-Hausdorff groups, whereas the projective dimension considered by
Nummela and by Mack, Morris and Ordman is defined in $\HTA$. We show that
this difference is harmless: the non-Hausdorff part of a topological abelian
group is governed by ordinary homological algebra in $\A$. For an abelian
group $A$, we denote by $A_{\mathrm{tri}}$ the group $A$ endowed with the
trivial topology.

\begin{prop}\label{trivial-topology-Ext}
Let $A$ and $N$ be abelian groups and let $n\ge0$.
\begin{itemize}
\item[(i)] For every $X\in\TA$,
$\Ext^{n,\ws}_{\TA}(X,N_{\mathrm{tri}})\cong\Ext^{n}_{\A}(X,N)$, where on
the right $X$ denotes the underlying group.
\item[(ii)] For every $B\in\TA$,
$\Ext^{n,\ws}_{\TA}(A_{\mathrm{tri}},B)\cong\Ext^{n}_{\A}(A,N_0(B))$.
\item[(iii)] $\pd_{\ws}(A_{\mathrm{tri}})=\pd_{\A}(A)\le1$.
\end{itemize}
\end{prop}

\begin{proof}
(i) Let $\mathbf F\to X$ be the canonical $\ws$-resolution of $X$. Each
$F_q$ is algebraically free (Remark~\ref{free-algebraic}), and each
weak-split extension $0\to K_q\to F_q\to K_{q-1}\to0$ is a short exact
sequence of groups; hence the underlying complex of $\mathbf F$ is a free
resolution of $X$ in $\A$. Since every homomorphism into a group with the
trivial topology is continuous,
$\Hom_{\TA}(F_q,N_{\mathrm{tri}})=\Hom_{\A}(F_q,N)$, and the two cochain
complexes coincide.

(ii) If $S$ is a pointed space with the trivial topology, then
$FS=(\Z[S]_0)_{\mathrm{tri}}$: a pointed continuous map $f\colon S\to B$
takes values in $\overline{\{f(\ast)\}}=N_0(B)$, so the induced homomorphism
takes values in $N_0(B)$, which has the trivial topology, and is therefore
continuous. Thus free abelian groups with the trivial topology are
$\ws$-projective (Example~\ref{ffree}). Let $0\to L\to Q\to A\to0$ be a free
resolution of $A$ in $\A$. Every pointed section of
$Q_{\mathrm{tri}}\to A_{\mathrm{tri}}$ is continuous, so
$0\to L_{\mathrm{tri}}\to Q_{\mathrm{tri}}\to A_{\mathrm{tri}}\to0$ is a
$\ws$-projective resolution of $A_{\mathrm{tri}}$. By
\cite[Lemma~3(ii)]{ERA2026},
$\Hom_{\TA}(Q_{\mathrm{tri}},B)\cong\Hom_{\A}(Q,N_0(B))$, naturally, and the
claim follows from Theorem~\ref{homotopy-ws-resolutions}.

(iii) By (ii), $\Ext^{2,\ws}_{\TA}(A_{\mathrm{tri}},B)=0$ for all $B$, so
$\pd_{\ws}(A_{\mathrm{tri}})\le1$ by Corollary~\ref{pd-Ext}.
If $A_{\mathrm{tri}}$ is $\ws$-projective, $A$ is free by
Corollary~\ref{ws-proj-free}; conversely, if $A$ is free, $A_{\mathrm{tri}}$
is $\ws$-projective by the proof of (ii).
\end{proof}

For $n=1$, Proposition~\ref{trivial-topology-Ext}(ii) together with
Theorem~\ref{mth} recovers \cite[Theorem~4]{ERA2026}.

\begin{prop}\label{hausdorff-comparison}
Let $X$ be a Hausdorff topological abelian group.
\begin{itemize}
\item[(i)] All the terms and kernels of the canonical $\ws$-resolution of
$X$ are Hausdorff. Hence, for Hausdorff $B$, $\Ext^{n,\ws}_{\TA}(X,B)$ can be
computed within $\HTA$.
\item[(ii)] $\pd_{\ws}(X)$ equals the least $n$ such that $X$ admits a
resolution of length $n$ in $\HTA$ by $\HTA$-$\ws$-projective objects whose
short exact pieces are weak-split extensions; that is, the projective
dimension in the sense of~\cite{Nummela73,MackMorrisOrdman1973}.
\end{itemize}
\end{prop}

\begin{proof}
(i) Hausdorff groups are Tychonoff, so $FH$ is Hausdorff for Hausdorff $H$
(Remark~\ref{free-algebraic}); kernels are subgroups of Hausdorff groups.

(ii) By Proposition~\ref{hausdorff-projectives}, a resolution of the kind
described is a $\ws$-projective resolution in $\TA$, so $\pd_{\ws}(X)$ is at
most the dimension in $\HTA$. Conversely, if $\pd_{\ws}(X)\le n$, then
$K_{n-1}$ is $\ws$-projective by Proposition~\ref{pd-characterization}, and
by (i) the truncated canonical resolution lies in $\HTA$.
\end{proof}

\begin{teo}\label{hausdorff-reduction}
Let $A,B\in\TA$.
\begin{itemize}
\item[(i)] For all $n\ge2$, the quotient $q_B\colon B\to HB$ induces
isomorphisms
\[
\Ext^{n,\ws}_{\TA}(A,B)\cong\Ext^{n,\ws}_{\TA}(A,HB).
\]
\item[(ii)] $\pd_{\ws}(A)\le\max\{\pd_{\ws}(HA),1\}$ and
$\pd_{\ws}(HA)\le\max\{\pd_{\ws}(A),2\}$.
\end{itemize}
\end{teo}

\begin{proof}
(i) Apply Theorem~\ref{Ext-second-variable} to the weak-split extension
$0\to N_0(B)\to B\to HB\to0$ of Lemma~\ref{hausdorff-quotient}. By
Proposition~\ref{trivial-topology-Ext}(i),
\[
\Ext^{m,\ws}_{\TA}(A,N_0(B))\cong\Ext^m_{\A}(A,N_0(B))=0
\qquad (m\ge2).
\]

(ii) Apply Theorem~\ref{weses} to $0\to N_0(A)\to A\to HA\to0$. By
Proposition~\ref{trivial-topology-Ext}(ii),
$\Ext^{m,\ws}_{\TA}(N_0(A),B)=0$ for $m\ge2$. Hence, for $n\ge2$, the
morphism
\[
\Ext^{n,\ws}_{\TA}(HA,B)\longrightarrow\Ext^{n,\ws}_{\TA}(A,B)
\]
is surjective, and for $n\ge3$ it is an isomorphism. Both inequalities follow from
Corollary~\ref{pd-Ext}.
\end{proof}

\begin{cor}\label{hausdorff-reduction-cor}
If $\pd_{\ws}(A)\ge2$, then $\pd_{\ws}(HA)\ge2$. Consequently, there exists
a topological abelian group of $\ws$-projective dimension at least two if
and only if there exists a Hausdorff one, if and only if Nummela's question
in~\cite{Nummela73} has a negative answer. Moreover, when looking for
$\Ext^{2,\ws}_{\TA}(A,B)\neq0$ one may assume that $A$ and $B$ are Hausdorff.
\end{cor}

\begin{proof}
The first assertion is Theorem~\ref{hausdorff-reduction}(ii); the second
follows from it and Proposition~\ref{hausdorff-comparison}(ii); the last one
follows from Theorem~\ref{hausdorff-reduction}(i) and the surjection
$\Ext^{2,\ws}_{\TA}(HA,B)\to\Ext^{2,\ws}_{\TA}(A,B)$ obtained in its proof.
\end{proof}

\section{Comparison with the standard extension functor}\label{comparisons}

This section places the weak-split extension functors
$\Ext^{*,\ws}_{\TA}$ in context by comparing them with the classical extension
functors $\Ext^*_{\A}$ of abelian group theory.
The comparison highlights the additional topological information encoded by
$\Ext^{*, \ws}_{\TA}$ and clarifies how it refines the purely algebraic theory.

\medskip

Let \(X,Y\in\TA\), and let
\(
\mathbf F \longrightarrow X
\)
be a \(\ws\)-projective resolution of \(X\) (for instance, the canonical
one). By Corollary~\ref{ws-proj-free}, each term \(F_q\) is algebraically a
free abelian group, and an augmented \(\ws\)-projective resolution is exact
as a sequence of abelian groups. Consequently, \(\mathbf F\) is
simultaneously a \(\ws\)-resolution in \(\TA\) and a projective resolution in
the category \(\A\) of abelian groups.
Therefore both
\(
\Ext^{*,\ws}_{\TA}(X,Y)\)
and
\(\Ext^*_{\A}(X,Y)
\)
may be computed from the same \(\ws\)-resolution \(\mathbf F\).

Fix a $\ws$--resolution $\mathbf F$ of $X$, and consider the following
cochain complexes:
\[
\Hom_{\TA}(\mathbf F,Y),\qquad
\Hom_{\A}(\mathbf F,Y),\qquad
\ho_{\TA}(\mathbf F,Y),
\]
where
\[
\Hom_{\TA}(\mathbf F,Y)^q=\Hom_{\TA}(F_q,Y), \qquad
\Hom_{\A}(\mathbf F,Y)^q=\Hom_{\A}(F_q,Y),
\]
and
\[
\ho_{\TA}(\mathbf F,Y)^q=
\Hom_{\A}(F_q,Y)/\Hom_{\TA}(F_q,Y).
\]
The coboundary maps are denoted by
$d^q_{\TA}$, $d^q_{\A}$, and $\ho(d^q_{\TA})$, respectively.

\medskip

Then there is a natural short exact sequence of cochain complexes
\[
\xymatrix{
0 \ar[r] &
\Hom_{\TA}(\mathbf F,Y) \ar[r] &
\Hom_{\A}(\mathbf F,Y) \ar[r] &
\ho_{\TA}(\mathbf F,Y) \ar[r] & 0 .
}
\]

\medskip

Recall Definition~\ref{defExtTA}:
\[
\Ext^{n,\ws}_{\TA}(X,Y)=
\Ker(d^{n+1}_{\TA})/\Ima(d^{n}_{\TA}),
\]
and the classical definition
\[
\Ext^n_{\A}(X,Y)=
\Ker(d^{n+1}_{\A})/\Ima(d^{n}_{\A})
\]
(see \cite[Chapter~IV, \S7]{Hilton-Stammbach}).

\medskip

The difference between algebraic and continuous homomorphisms, at the
level of resolutions, is measured by the following auxiliary invariant.

Since the differentials of $\mathbf F$ are continuous homomorphisms, the coboundary operators of $\Hom_{\A}(\mathbf F,Y)$ preserve the subcomplex $\Hom_{\TA}(\mathbf F,Y)$, and therefore induce coboundary maps on the quotient complex $\ho_{\TA}(\mathbf F,Y)$.

\begin{defi}
Let $X,Y\in\TA$. The \emph{Ext--connection functor} is defined by
\[
\ex^{n,\ws}_{\TA}(X,Y)=
\Ker\bigl(\ho(d^{n+1}_{\TA})\bigr)/
\Ima\bigl(\ho(d^{n}_{\TA})\bigr).
\]
\end{defi}
\begin{prop}\label{ex-independence}
Up to canonical isomorphism, $\ex^{n,\ws}_{\TA}(X,Y)$ does not depend on the
chosen $\ws$-projective resolution of $X$. Moreover, it is a functor,
contravariant in $X$ and covariant in $Y$, and the short exact sequence of
cochain complexes above induces, for any two resolutions, isomorphic long
exact cohomology sequences.
\end{prop}

\begin{proof}
For a chain complex $\mathbf P$ in $\TA$, the assignments
$\mathbf P\mapsto\Hom_{\TA}(\mathbf P,Y)$,
$\mathbf P\mapsto\Hom_{\A}(\mathbf P,Y)$ and
$\mathbf P\mapsto\ho_{\TA}(\mathbf P,Y)$ are additive contravariant functors
from chain complexes in $\TA$ to cochain complexes of abelian groups, and the
sequence
$0\to\Hom_{\TA}(\mathbf P,Y)\to\Hom_{\A}(\mathbf P,Y)\to\ho_{\TA}(\mathbf P,Y)\to0$
is natural in $\mathbf P$. Let $f\colon\mathbf P\to\mathbf Q$ be a chain map in
$\TA$ and let $h=(h_q\colon P_q\to Q_{q+1})$ be a homotopy between $f$ and
$f'$ consisting of continuous homomorphisms. Then $h^*$ is a cochain homotopy
between $f^*$ and $f'^*$ on $\Hom_{\A}(-,Y)$; since $h^*$ maps continuous
homomorphisms to continuous homomorphisms, it restricts to a homotopy on
$\Hom_{\TA}(-,Y)$ and induces one on the quotient $\ho_{\TA}(-,Y)$. Hence each
of the three functors sends chain homotopic maps to cochain homotopic maps.

Now let $\mathbf P$ and $\mathbf Q$ be $\ws$-projective resolutions of $X$. By
Theorem~\ref{homotopy-ws-resolutions} there are chain maps
$f\colon\mathbf P\to\mathbf Q$ and $g\colon\mathbf Q\to\mathbf P$ in $\TA$,
lifting $\id_X$, with $gf\simeq\id$ and $fg\simeq\id$ through continuous
homotopies. By the previous paragraph, $f^*$ induces isomorphisms
$H^n(\ho_{\TA}(\mathbf Q,Y))\cong H^n(\ho_{\TA}(\mathbf P,Y))$, with inverse
induced by $g^*$, and similarly for the other two complexes. These
isomorphisms do not depend on the choice of $f$, since any two lifts of
$\id_X$ are homotopic, and they are compatible with composition for three
resolutions, by the same uniqueness. Since $(f^*,f^*,f^*)$ is a morphism of
short exact sequences of cochain complexes, the induced isomorphisms commute
with the connecting morphisms, so the long exact sequences are isomorphic.

Functoriality in $X$ follows in the same way from the existence, and
uniqueness up to continuous homotopy, of chain maps lifting a morphism
$X\to X'$ (see the proof of Theorem~\ref{homotopy-ws-resolutions});
functoriality in $Y$ is clear.
\end{proof}

Applying the long exact cohomology sequence associated with the short exact sequence of cochain complexes above, see 
Theorem~2.1 of \cite[page~121]{Hilton-Stammbach}, we obtain the
following comparison result.

\begin{teo}\label{comparison}
Let $X,Y$ be topological abelian groups.
\begin{itemize}
\item[(i)]
There exists a connecting morphism, natural in both variables $X$ and $Y$,
\[
\ex^{q,\ws}_{\TA}(X,Y)\longrightarrow
\Ext^{q+1,\ws}_{\TA}(X,Y),
\]
yielding a long exact sequence
\[
\cdots \to
\Ext^{q,\ws}_{\TA}(X,Y)\to
\Ext^q_{\A}(X,Y)\to
\ex^{q,\ws}_{\TA}(X,Y)
\]
\[
\to
\Ext^{q+1, \ws}_{\TA}(X,Y)\to \cdots .
\]

\item[(ii)]
The following sequence is exact:
\[
0 \to \Hom_{\TA}(X,Y)\to
\Hom_{\A}(X,Y)\to
\ex^{0,\ws}_{\TA}(X,Y)\to
\Ext^{1,\ws}_{\TA}(X,Y)
\]
\[
\to \Ext^1_{\A}(X,Y)
\to \ex^{1,\ws}_{\TA}(X,Y)\to
\Ext^{2,\ws}_{\TA}(X,Y)\to 0,
\]
and for all $q\ge 2$ there are natural isomorphisms
\[
\ex^{q,\ws}_{\TA}(X,Y)\cong
\Ext^{q+1, \ws}_{\TA}(X,Y).
\]
\end{itemize}
\end{teo}

\begin{proof}
Part~(i) is an immediate consequence of
\cite[Theorem~2.1]{Hilton-Stammbach}.
Part~(ii) follows from~(i) together with the fact that
$\Ext^q_{\A}(X,Y)=0$ for all $q\ge2$.
\end{proof}

\medskip

If $X$ is $\ws$--projective, then
\[
\ex^{0,\ws}_{\TA}(X,Y)=
\Hom_{\A}(X,Y)/\Hom_{\TA}(X,Y).
\]
For general objects, the description of $\ex^{0,\ws}_{\TA}$ involves the topology
of the canonical weak-split extension.

Let
\[
\xymatrix{
0 \ar[r] &
K_0 \ar[r]^{j_0^X} &
FX \ar[r]^{\varepsilon_X} &
X \ar[r] & 0
}
\]
be the canonical weak-split extension associated to $X$.

\begin{prop}
For all $X,Y\in\TA$, one has
\[
\ex^{0, \ws}_{\TA}(X,Y)=
\{\, [f]\in
\Hom_{\A}(FX,Y)/\Hom_{\TA}(FX,Y)
\mid
f\, j_0^X \text{ is continuous}\,\}.
\]
\end{prop}

\begin{proof}
Compute with the canonical resolution, so that $F_0=FX$ and
$d_1=j_0^Xp_1$, where $p_1\colon F_1\to K_0$ is a quotient map. Since
$\ho_{\TA}(\mathbf F,Y)^{-1}=0$,
$\ex^{0,\ws}_{\TA}(X,Y)=\Ker(\ho(d^1_{\TA}))$, which consists of the classes
$[f]$ such that $fd_1=(fj_0^X)p_1$ is continuous. As $p_1$ is a quotient map,
this happens if and only if $fj_0^X$ is continuous.
\end{proof}

The morphism
\[
\Hom_{\A}(X,Y)\longrightarrow \ex^{0,\ws}_{\TA}(X,Y)
\]
maps $u$ to the class $[u\varepsilon_X]$, while the connecting morphism
\[
\ex^{0,\ws}_{\TA}(X,Y)\longrightarrow \Ext^{1, \ws}_{\TA}(X,Y)
\]
assigns to $[f]$ the weak-split extension arising from the pushout
\[
\xymatrix{
K_0 \ar[r]^{f j_0^X} \ar[d]_{j_0^X} &
Y \ar[d]^{\alpha} \\
FX \ar[r]^{u} \ar[d]_{\varepsilon_X} &
Z \ar[d]^{\beta} \\
X \ar[r]^{\id_X} &
X .
}
\]

\medskip

Observe that $\ex^{0,\ws}_{\TA}(X,Y)=0$ if and only if every algebraic homomorphism $f:FX\to Y$ whose restriction to $K_0$ is continuous is itself continuous.

Since every abelian group has projective dimension at most one, we obtain
the following vanishing result.

\begin{cor}
Let $X,Y\in\TA$ and suppose that $\pd_{\ws}(X)\le1$ (for instance, $X$
$\ws$-projective; see Remark~\ref{pdim} for the case of abelian
$k_\omega$-groups). Then for all $q\ge2$,
\[
\Ext^{q,\ws}_{\TA}(X,Y)=0,
\qquad
\Ext^q_{\A}(X,Y)=0,
\qquad
\ex^{q,\ws}_{\TA}(X,Y)=0.
\]
\end{cor}

\begin{proof}
The first equality is Corollary~\ref{pd-Ext}, the second holds for all
abelian groups, and the third follows from Theorem~\ref{comparison}(ii).
\end{proof}

\medskip

Recall that an abelian group is injective if and only if it is divisible
\cite[Theorem~7.1]{Hilton-Stammbach}. Hence we obtain:

\begin{prop}
If $X,Y\in\TA$ and $Y$ is divisible, then
\[
\Ext^1_{\A}(X,Y)=0,
\qquad
\ex^{1,\ws}_{\TA}(X,Y)\cong \Ext^{2,\ws}_{\TA}(X,Y).
\]
Moreover, there is a natural exact sequence
\[
0 \to
\Hom_{\TA}(X,Y) \to
\Hom_{\A}(X,Y) \to
\ex^{0,\ws}_{\TA}(X,Y) \to
\Ext^{1,\ws}_{\TA}(X,Y) \to 0 .
\]
\end{prop}

Since $\mathbb Q/\mathbb Z$ and $\mathbb T=\mathbb R/\mathbb Z$ are divisible,
we obtain:

\begin{cor}
For every $X\in\TA$, the following sequences are exact:
\[
0 \to
\Hom_{\TA}(X,\mathbb Q/\mathbb Z) \to
\Hom_{\A}(X,\mathbb Q/\mathbb Z) \to
\ex^{0,\ws}_{\TA}(X,\mathbb Q/\mathbb Z)
\]
\[
\to
\Ext^{1,\ws}_{\TA}(X,\mathbb Q/\mathbb Z) \to 0 ,
\]
\[
0 \to
\Hom_{\TA}(X,\mathbb T) \to
\Hom_{\A}(X,\mathbb T) \to
\ex^{0,\ws}_{\TA}(X,\mathbb T)
\]
\[
\to
\Ext^{1,\ws}_{\TA}(X,\mathbb T) \to 0 .
\]
\end{cor}

\begin{cor}
For every $X\in\TA$, there is an exact sequence
\[
0\to
\Hom_{\TA}(X,\mathbb Z) \to
\Hom_{\A}(X,\mathbb Z) \to
\ex^{0,\ws}_{\TA}(X,\mathbb Z) \to
\Ext^{1,\ws}_{\TA}(X,\mathbb Z)
\]
\[
\to \Ext^1_{\A}(X,\mathbb Z)
\to \ex^{1,\ws}_{\TA}(X,\mathbb Z) \to
\Ext^{2,\ws}_{\TA}(X,\mathbb Z) \to 0 .
\]
\end{cor}

\begin{obs}
The comparison theorem shows that the relative groups
\[
\Ext^{*,\ws}_{\TA}
\]
fit into an exact framework relating continuous and purely algebraic
homological algebra.

The groups
\[
\ex^{*,\ws}_{\TA}
\]
may be interpreted as obstruction groups measuring the failure of
algebraic homomorphisms and extensions to admit compatible topological
structures. In this sense,
\[
\Ext^{*,\ws}_{\TA}
\]
refines the classical extension theory of abelian groups by retaining
the topological information that is invisible to
\(\Ext^*_{\A}\).
\end{obs}

\subsection{Locally compact groups and Moskowitz's theory}\label{sec:moskowitz}

For Hausdorff topological abelian groups $A$ and $B$, let $\Ext(A,B)$
denote the group of equivalence classes of all extensions of $B$ by $A$ in
$\TA$, with the Baer sum~\cite{BELLO2017379}. When $A,B\in\LCA$, the
corresponding group of extensions in $\LCA$ is the one studied by
Fulp and Griffith~\cite{FulpGriffith1971}; by
\cite[Theorem~6.6]{Moskowitz1967} it agrees, under suitable hypotheses on
$A$ and $B$, with Moskowitz's derived functor $\Ext^1$.

\begin{prop}\label{ws-in-Ext}
Let $A$ and $B$ be Hausdorff topological abelian groups.
\begin{itemize}
\item[(i)] Forgetting the weak splitting defines an injective homomorphism
$E^{\ws}_{\TA}(A,B)\to\Ext(A,B)$.
\item[(ii)] If $A,B\in\LCA$, the middle term of every
weak-split extension of $B$ by $A$ belongs to $\LCA$, so that
$E^{\ws}_{\TA}(A,B)$ is a subgroup of the group of extensions in
$\LCA$.
\end{itemize}
\end{prop}

\begin{proof}
(i) Weak-split extensions of Hausdorff groups have Hausdorff middle term
(Lemma~\ref{hausdorff-quotient}(ii)), and both groups use the same notion
of equivalence, so the map is well defined and injective. It is additive
because the Baer sum of weak-split extensions (Corollary~\ref{Baer-sum} with
$n=1$) is computed by the same direct sums, pullbacks and pushouts in $\TA$
as the Baer sum in $\Ext(A,B)$.
(ii) By Proposition~\ref{sectionretraction}(iii), the middle term is
homeomorphic to $B\times A$.
\end{proof}

The inclusion in Proposition~\ref{ws-in-Ext} is far from surjective.

\begin{prop}\label{connected-tot-disc}
If $A$ is connected and $B$ is totally disconnected, then
\[
\Ext^{1,\ws}_{\TA}(A,B)\cong E^{\ws}_{\TA}(A,B)=0 .
\]
\end{prop}

\begin{proof}
Let $0\to B\xrightarrow{j}X\xrightarrow{p}A\to0$ be weak-split, with pointed
continuous section ${\bf s}$. The continuous map
$(x,y)\mapsto{\bf s}(x)+{\bf s}(y)-{\bf s}(x+y)$ takes values in $j(B)$ and
vanishes at $(0,0)$. Since $A\times A$ is connected and $j(B)\cong B$ is
totally disconnected, it vanishes identically. Hence ${\bf s}$ is a
continuous homomorphic section and the extension splits.
\end{proof}

\begin{ej}\label{T-Z}
For $A=\Torus$ and $B=\Z$, Proposition~\ref{connected-tot-disc} gives
$E^{\ws}_{\TA}(\Torus,\Z)=0$, whereas the group of extensions of $\Z$ by
$\Torus$ in $\LCA$ is isomorphic to $\widehat{\Torus}\cong\Z$
\cite[Theorems~6.3 and~6.6]{Moskowitz1967}, generated by the class of
$0\to\Z\to\R\to\Torus\to0$. Thus the extension $\R\to\Torus$, the basic
non-trivial extension in Moskowitz's theory, is invisible to the
weak-split theory.
\end{ej}

The two theories also have very different projective objects. In
Moskowitz's theory, $\R$ is projective~\cite[Section~III]{Moskowitz1967}.
On the other hand, $\R$ is not $\ws$-projective, since it is not
algebraically free (Corollary~\ref{ws-proj-free}); more precisely, a group
in $\LCA$ is $\ws$-projective if and only if it is a discrete free abelian
group (Corollary~\ref{LCA-projectives}).

\begin{obs}\label{LCA-leaves}
The weak-split theory cannot be developed inside $\LCA$.
\begin{itemize}
\item[(i)] If $A\in\LCA$ is not discrete, then $FA\notin\LCA$. Indeed, $FA$ is
algebraically free (Remark~\ref{free-algebraic}), so by Dudley's
theorem~\cite[Corollary~2]{Dudley1961} the only locally compact Hausdorff
group topology on it is the discrete one; but $A$ is a Tychonoff space and
hence embeds topologically in $FA$~\cite{Graev1948}, so $FA$ is not
discrete. In particular, the canonical $\ws$-resolution of a non-discrete
group in $\LCA$ leaves $\LCA$.
\item[(ii)] More generally, no non-discrete $A\in\LCA$ admits a
$\ws$-projective resolution with all its terms in $\LCA$. By
Corollary~\ref{LCA-projectives}, such terms would be discrete, and a
weak-split epimorphism $D\to A$ with $D$ discrete is impossible: a
continuous section ${\bf s}\colon A\to D$ is injective, so each
$\{a\}={\bf s}^{-1}({\bf s}(a))$ would be open in $A$.
\end{itemize}
This contrasts with Moskowitz's theory, whose projective objects
$\R^n\times\Z^{(\sigma)}$ lie in $\LCA$, and it is one of the reasons for
working in the whole category $\TA$.
\end{obs}

Finally, Moskowitz's $\Ext^n$ vanish for
$n\ge2$ wherever they are defined, while for $\Ext^{n,\ws}_{\TA}$ this is
precisely the open problem discussed in
Section~\ref{sec:hausdorff-reduction} and at the end of the paper.

We close this section with a permanence property in the second variable,
which extends to all degrees, for weak-split extensions, the corresponding
result for $\Ext$ in \cite[Theorem~16]{BELLO2017379}.

\begin{prop}\label{Ext-products}
For every $A\in\TA$ and every family $(B_\alpha)$ in $\TA$,
\[
\Ext^{n,\ws}_{\TA}\Bigl(A,\prod_\alpha B_\alpha\Bigr)\cong
\prod_\alpha\Ext^{n,\ws}_{\TA}(A,B_\alpha),\qquad n\ge0 .
\]
\end{prop}

\begin{proof}
For every $\ws$-projective resolution $\mathbf F$ of $A$,
\[
\Hom_{\TA}\Bigl(\mathbf F,\prod_\alpha B_\alpha\Bigr)\cong\prod_\alpha\Hom_{\TA}(\mathbf F,B_\alpha)
\]
as cochain complexes, and cohomology commutes with products of cochain
complexes of abelian groups.
\end{proof}

\section{$n$-fold weak-split extensions and the Yoneda interpretation of $\Ext^{n,\ws}_{\TA}$}\label{sec:yoneda} 
 
 The purpose of this section is to extend the classification theorem of Section~\ref{sec:wses} to higher extension groups. More precisely, we introduce a notion of $n$-fold weak-split extension and show that its equivalence classes are naturally classified by the relative extension groups \[ \Ext^{n,\ws}_{\TA}(A,B). \] This construction is the weak-split analogue of the classical Yoneda interpretation of higher Ext-groups; see, for example, Mac~Lane~\cite[Chapter~III]{MacLaneHomology}, Hilton--Stammbach~\cite[Chapter~IV]{Hilton-Stammbach}, and Borceux~\cite[Chapter~8]{Borceux1}. 
 
 \subsection{$n$-fold weak-split extensions} 
 
 \begin{defi}\label{n-ws-extension}
Let $A,B\in\TA$ and let $n\geq1$. An \emph{$n$-fold weak-split
extension of $B$ by $A$} is a sequence
\[
\xymatrix{
0 \ar[r] &
B \ar[r]^{j_n} &
E_n \ar[r]^{\partial_n} &
E_{n-1} \ar[r] &
\cdots \ar[r] &
E_1 \ar[r]^{\partial_1} &
A \ar[r] &
0
}
\]
satisfying the following conditions.

Put
\[
E_0=A,
\qquad
K_0=A,
\qquad
\iota_0=\id_A.
\]
For every $1\leq i\leq n$, let
\[
p_i\colon E_i\longrightarrow K_{i-1}
\]
be the unique morphism induced by $\partial_i$, that is,
\[
\partial_i=\iota_{i-1}p_i,
\]
where
\[
\iota_{i-1}\colon K_{i-1}\longrightarrow E_{i-1}
\]
is the kernel inclusion. Define
\[
K_i=\Ker(p_i),
\]
and denote its kernel inclusion by
\[
\iota_i\colon K_i\longrightarrow E_i.
\]

We require that, for every $1\leq i\leq n$, the sequence
\[
0\longrightarrow K_i
\xrightarrow{\iota_i}
E_i
\xrightarrow{p_i}
K_{i-1}
\longrightarrow0
\]
be a weak-split extension. Finally, the morphism $j_n$ is required to
identify $B$ with $K_n$; equivalently, there exists an isomorphism
\[
\lambda\colon B\longrightarrow K_n
\]
such that
\[
j_n=\iota_n\lambda.
\]
\end{defi}

  We shall also refer to such a sequence as a \emph{$\ws$-$n$-extension}. 
 
 \begin{defi} Two $\ws$-$n$-extensions \[ E= \xymatrix{ 0 \ar[r] & B \ar[r] & E_n \ar[r] & \cdots \ar[r] & E_1 \ar[r] & A \ar[r] & 0 } \] and \[ E'= \xymatrix{ 0 \ar[r] & B \ar[r] & E'_n \ar[r] & \cdots \ar[r] & E'_1 \ar[r] & A \ar[r] & 0 } \] are said to be \emph{equivalent} if there exists a finite zig-zag of morphisms of $n$-fold extensions connecting $E$ and $E'$ and inducing the identity on $A$ and $B$. \end{defi} We denote by \[ E_{\TA}^{n,\ws}(A,B) \] the set of equivalence classes of $\ws$-$n$-extensions of $B$ by $A$. Observe that \[ E_{\TA}^{1,\ws}(A,B)=E_{\TA}^{\ws}(A,B), \] so that the case $n=1$ treated in Section~\ref{sec:wses} is recovered. 
 
 \subsection{The Yoneda classification theorem}

Throughout this subsection we fix the canonical $\ws$-projective resolution
of $A$,
\[
\cdots \longrightarrow F_2 \xrightarrow{d_2} F_1
\xrightarrow{d_1} F_0 \xrightarrow{\varepsilon_A} A
\longrightarrow0 ,
\]
with weak-split extensions
$0\to K_q\xrightarrow{\iota_q}F_q\xrightarrow{p_q}K_{q-1}\to0$ for
$q\geq0$, where $K_{-1}=A$, $p_0=\varepsilon_A$ and $d_q=\iota_{q-1}p_q$.

\begin{lem}\label{kernel-identification}
Let $n\geq1$. Composition with $p_n$ induces an isomorphism
\[
\Hom_{\TA}(K_{n-1},B)\cong\Ker(d_{n+1}^*),
\]
under which
$\operatorname{Im}(d_n^*)$ corresponds to $\iota_{n-1}^*\Hom_{\TA}(F_{n-1},B)$.
Hence
\[
\Ext^{n,\ws}_{\TA}(A,B)\cong
\Coker\bigl(\iota_{n-1}^*\colon\Hom_{\TA}(F_{n-1},B)\to\Hom_{\TA}(K_{n-1},B)\bigr).
\]
\end{lem}

\begin{proof}
A morphism $u\colon F_n\to B$ satisfies $ud_{n+1}=u\iota_np_{n+1}=0$ if and
only if $u\iota_n=0$, since $p_{n+1}$ is surjective. As $p_n$ is the cokernel
of $\iota_n$ in $\TA$, this holds if and only if $u=vp_n$ for a unique
$v\colon K_{n-1}\to B$. Moreover, $wd_n=(w\iota_{n-1})p_n$ for
$w\colon F_{n-1}\to B$.
\end{proof}

\begin{defi}\label{E(v)}
Let $n\geq1$ and $v\colon K_{n-1}\to B$. Let $P_v$ be the pushout of
$\iota_{n-1}$ and $v$, with canonical morphisms $j_v\colon B\to P_v$ and
$c_v\colon F_{n-1}\to P_v$, so that $c_v\iota_{n-1}=j_vv$. By
Proposition~\ref{exact-structure}, the induced sequence
$0\to B\xrightarrow{j_v}P_v\to K_{n-2}\to0$ is weak-split. Splicing it with
$0\to K_{n-2}\to F_{n-2}\to\cdots\to F_0\to A\to0$ (if $n\ge2$) we obtain a
$\ws$-$n$-extension
\[
\mathcal E(v)\colon\quad
0\to B\xrightarrow{j_v}P_v\to F_{n-2}\to\cdots\to F_0\xrightarrow{\varepsilon_A}A\to0 .
\]
\end{defi}

Let
$E=(0\to B\xrightarrow{j_n}E_n\xrightarrow{\partial_n}\cdots\xrightarrow{\partial_1}A\to0)$
be a $\ws$-$n$-extension, with weak-split pieces
$0\to L_i\to E_i\to L_{i-1}\to0$, $L_0=A$, $L_n=j_n(B)$. A \emph{lifting} of
$E$ is a family of morphisms $\phi_q\colon F_q\to E_{q+1}$,
$0\le q\le n-1$, such that $\partial_1\phi_0=\varepsilon_A$ and
$\partial_{q+1}\phi_q=\phi_{q-1}d_q$ for $1\le q\le n-1$. For a lifting
$\phi$, the morphism $\phi_{n-1}\iota_{n-1}$ takes values in
$L_n=j_n(B)$ (because $\partial_n\phi_{n-1}\iota_{n-1}=\phi_{n-2}d_{n-1}\iota_{n-1}=0$,
respectively $\partial_1\phi_0\iota_0=\varepsilon_A\iota_0=0$ if $n=1$), so
there is a unique morphism $v_\phi\colon K_{n-1}\to B$ with
$j_nv_\phi=\phi_{n-1}\iota_{n-1}$.

\begin{lem}\label{liftings}
Let $E$ be a $\ws$-$n$-extension of $B$ by $A$.
\begin{itemize}
\item[(i)] $E$ admits a lifting.
\item[(ii)] If $\phi,\phi'$ are liftings of $E$, then
$v_\phi-v_{\phi'}\in\iota_{n-1}^*\Hom_{\TA}(F_{n-1},B)$.
\item[(iii)] If $\mu\colon E\to E'$ is a morphism of $\ws$-$n$-extensions
inducing the identity on $A$ and on $B$, and $\phi$ is a lifting of $E$,
then $\mu\phi=(\mu_{q+1}\phi_q)_q$ is a lifting of $E'$ and
$v_{\mu\phi}=v_\phi$.
\item[(iv)] If $\phi$ is a lifting of $E$, there is a morphism of
$\ws$-$n$-extensions $\mathcal E(v_\phi)\to E$ inducing the identity on $A$
and on $B$.
\end{itemize}
\end{lem}

\begin{proof}
(i) Since $F_0$ is $\ws$-projective, $\varepsilon_A$ lifts along the
weak-split epimorphism $E_1\to L_0=A$. If $\phi_0,\dots,\phi_{q-1}$ are
constructed ($q\le n-1$), then $\phi_{q-1}\iota_{q-1}$ takes values in
$L_q=\Ker(E_q\to L_{q-1})$, by the same computation as above, so
$\phi_{q-1}d_q=(\phi_{q-1}\iota_{q-1})p_q$ takes values in $L_q$ and lifts
along the weak-split epimorphism $E_{q+1}\to L_q$ to $\phi_q$.

(ii) Put $\delta_q=\phi_q-\phi'_q$. Arguing as in the proof of
Theorem~\ref{homotopy-ws-resolutions}, we find $h_q\colon F_q\to E_{q+2}$,
$0\le q\le n-2$, with $\partial_2h_0=\delta_0$ and
$\partial_{q+2}h_q=\delta_q-h_{q-1}d_q$. Then
$W=\delta_{n-1}-h_{n-2}d_{n-1}$ (with $W=\delta_0$ if $n=1$) satisfies
$\partial_nW=0$, so $W=j_nw$ for some $w\colon F_{n-1}\to B$, and
$W\iota_{n-1}=\delta_{n-1}\iota_{n-1}$ since $d_{n-1}\iota_{n-1}=0$. Hence
$j_n(v_\phi-v_{\phi'})=j_nw\iota_{n-1}$, and $v_\phi-v_{\phi'}=\iota_{n-1}^*(w)$.

(iii) The lifting equations for $\mu\phi$ follow from
$\partial'_{q+1}\mu_{q+1}=\mu_q\partial_{q+1}$ and $\mu_0=\id_A$, and
$j'_nv_{\mu\phi}=\mu_n\phi_{n-1}\iota_{n-1}=\mu_nj_nv_\phi=j'_nv_\phi$.

(iv) Put $\mu_i=\phi_{i-1}\colon F_{i-1}\to E_i$ for $1\le i\le n-1$, and let
$\mu_n\colon P_{v_\phi}\to E_n$ be the morphism induced by $j_n$ and
$\phi_{n-1}$, which agree on $K_{n-1}$ since
$\phi_{n-1}\iota_{n-1}=j_nv_\phi$. The lifting equations show that these
morphisms commute with the differentials; on $B$ and on $A$ they are the
identity.
\end{proof}

\begin{teo}[Yoneda classification theorem]\label{higher-yoneda}
Let $A,B\in\TA$ and $n\geq1$. The assignment $v\mapsto[\mathcal E(v)]$
induces a bijection
\[
\Phi_n\colon\Ext^{n,\ws}_{\TA}(A,B)\longrightarrow E^{n,\ws}_{\TA}(A,B),
\]
natural in $A$ and $B$, where $\Ext^{n,\ws}_{\TA}(A,B)$ is identified with
$\Coker(\iota_{n-1}^*)$ as in Lemma~\ref{kernel-identification}. Its inverse
sends the class of a $\ws$-$n$-extension $E$ to the class of $v_\phi$, for
any lifting $\phi$ of $E$.
\end{teo}

\begin{proof}
By Lemma~\ref{liftings}(i)--(iii), $\Psi_n[E]=[v_\phi]$ is a well-defined
map $E^{n,\ws}_{\TA}(A,B)\to\Coker(\iota_{n-1}^*)$: it does not depend on the
lifting, and it is constant along morphisms of extensions, hence along
zig-zags.

For $v\colon K_{n-1}\to B$, the identities $F_q\to F_q$ ($q\le n-2$)
together with $c_v$ form a lifting of $\mathcal E(v)$, and
$c_v\iota_{n-1}=j_vv$; hence $\Psi_n[\mathcal E(v)]=[v]$.

$\Phi_n$ is well defined: if $v=v'+w\iota_{n-1}$ with
$w\colon F_{n-1}\to B$, then replacing $c_{v'}$ by $c_{v'}+j_{v'}w$ in the
previous lifting of $\mathcal E(v')$ gives another lifting $\phi$ (since
$\partial j_{v'}=0$), with $v_\phi=v'+w\iota_{n-1}=v$. By
Lemma~\ref{liftings}(iv) there is a morphism
$\mathcal E(v)\to\mathcal E(v')$ inducing the identity on $A$ and $B$, so
$[\mathcal E(v)]=[\mathcal E(v')]$.

Finally, $\Psi_n\Phi_n=\id$ by the second paragraph, and
$\Phi_n\Psi_n=\id$ by Lemma~\ref{liftings}(iv). Hence $\Phi_n$ is a bijection
with inverse $\Psi_n$.

Naturality. A morphism $g\colon B\to B'$ acts on $E^{n,\ws}_{\TA}(-,B)$ by
pushing out the first weak-split piece $0\to B\to E_n\to L_{n-1}\to0$ along
$g$, which is again weak-split by Proposition~\ref{exact-structure}; the
canonical morphism $E\to g_*E$ is $g$ on $B$ and the identity on $A$,
so composing a lifting $\phi$ of $E$ with it gives a lifting of $g_*E$ with
associated morphism $gv_\phi$, and $\Psi_n$ commutes with $g_*$. A morphism
$f\colon A'\to A$ acts by pulling back the last piece $E_1\to A$ along $f$
(again weak-split), and on $\Ext$ through a chain map
$\mathbf F(A')\to\mathbf F(A)$ lifting $f$
(Theorem~\ref{homotopy-ws-resolutions}); composing this chain map with a
lifting of $E$, and factoring the degree-zero component through the
pullback, gives a lifting of $f^*E$, whence $\Psi_n$ commutes with $f^*$.
\end{proof}

\begin{cor}\label{Baer-sum}
The Baer sum of $\ws$-$n$-extensions (direct sum, followed by pullback along
the diagonal $A\to A\oplus A$ and pushout along the codiagonal
$B\oplus B\to B$) is well defined on $E^{n,\ws}_{\TA}(A,B)$ and makes
$\Phi_n$ an isomorphism of abelian groups.
\end{cor}

\begin{proof}
The constructions above work verbatim with the canonical resolution of $A$
replaced by any $\ws$-projective resolution, compatibly with the comparison
isomorphisms of Theorem~\ref{homotopy-ws-resolutions}: composing a
comparison chain map with a lifting gives a lifting. Direct sums, pullbacks of the last piece and pushouts of the first piece of
$\ws$-$n$-extensions are again $\ws$-$n$-extensions
(Proposition~\ref{exact-structure}). If $\phi$ and $\phi'$ are liftings of
$E$ and $E'$, then $\phi\oplus\phi'$ is a lifting of $E\oplus E'$ over
$\mathbf F(A)\oplus\mathbf F(A)$, with associated morphism $v_\phi\oplus v_{\phi'}$;
by naturality of $\Psi_n$ (Theorem~\ref{higher-yoneda}) with respect to the
diagonal and the codiagonal, the Baer sum corresponds to
$[v_\phi]+[v_{\phi'}]$. In particular the Baer sum is well defined on
classes and $\Phi_n$ is additive.
\end{proof}

\begin{obs}
For $n=1$, Theorem~\ref{higher-yoneda} and Corollary~\ref{Baer-sum} recover
Theorem~\ref{mth}, together with its compatibility with the Baer sum of
\cite{ERA2026}.
\end{obs}
 
 \subsection{Splicing of weak-split extensions}

The following construction is the weak-split analogue of the classical
splicing of extensions, also called the Yoneda product; see, for example,
\cite[Chapter~III]{MacLaneHomology} and
\cite[Chapter~IV]{Hilton-Stammbach}.

Let
\[
\mathcal E=
\left(
0\longrightarrow B
\xrightarrow{i}
E_n
\longrightarrow
E_{n-1}
\longrightarrow
\cdots
\longrightarrow
E_1
\xrightarrow{q}
A
\longrightarrow0
\right)
\]
be a $\ws$-$n$-extension of $B$ by $A$, and let
\[
\mathcal F=
\left(
0\longrightarrow C
\longrightarrow
F_m
\longrightarrow
F_{m-1}
\longrightarrow
\cdots
\longrightarrow
F_1
\xrightarrow{r}
B
\longrightarrow0
\right)
\]
be a $\ws$-$m$-extension of $C$ by $B$.

\begin{defi}
The \emph{splice} of $\mathcal F$ and $\mathcal E$ is the sequence
\[
\mathcal F\star\mathcal E=
\left(
0\longrightarrow C
\longrightarrow
F_m
\longrightarrow
\cdots
\longrightarrow
F_1
\xrightarrow{\,ir\,}
E_n
\longrightarrow
\cdots
\longrightarrow
E_1
\longrightarrow
A
\longrightarrow0
\right).
\]
\end{defi}

\begin{prop}
The sequence $\mathcal F\star\mathcal E$ is a
$\ws$-$(m+n)$-extension of $C$ by $A$.
\end{prop}

\begin{proof}
The sequence $\mathcal F\star\mathcal E$ is exact, since the image of
\[
F_1\xrightarrow{r}B\xrightarrow{i}E_n
\]
coincides with the kernel of the morphism from $E_n$ to the next term of
$\mathcal E$.

Moreover, the weak-split short exact sequences associated with
$\mathcal F\star\mathcal E$ are precisely the weak-split short exact
sequences occurring in $\mathcal F$ and in $\mathcal E$. Hence every stage
of the spliced sequence is weak-split.
\end{proof}

\begin{prop}
The equivalence class of $\mathcal F\star\mathcal E$ depends only on the
equivalence classes of $\mathcal E$ and $\mathcal F$. Consequently, splicing
induces a map
\[
E_{\TA}^{m,\ws}(B,C)\times E_{\TA}^{n,\ws}(A,B)
\longrightarrow
E_{\TA}^{m+n,\ws}(A,C),
\]
given by
\[
([\mathcal F],[\mathcal E])
\longmapsto
[\mathcal F\star\mathcal E].
\]
This operation is associative.
\end{prop}

\begin{proof}
A morphism of $\ws$-$n$-extensions and a morphism of
$\ws$-$m$-extensions inducing the identity on the common object $B$ splice
to a morphism between the corresponding $\ws$-$(m+n)$-extensions.
Therefore, finite zig-zags of morphisms of extensions also splice, proving
that the operation is well defined on equivalence classes.

Associativity follows directly from the fact that concatenating three
sequences of morphisms does not depend on the order in which the two
successive splicings are performed.
\end{proof}

\begin{obs}
The operation above is the extension-theoretic counterpart of the Yoneda
product. Once the isomorphisms
\[
\Phi_n\colon
\Ext_{\TA}^{n,\ws}(A,B)
\longrightarrow
E_{\TA}^{n,\ws}(A,B)
\]
have been established, it is natural to compare splicing with the
corresponding composition product on the relative $\Ext$-groups, as in the
classical case; we do not pursue this here.
\end{obs}

\section{Further directions and higher $\ws$-projective dimension}\label{sec:further}

A natural question arising from the preceding theory concerns the possible
existence of topological abelian groups of $\ws$-projective dimension greater
than one. This question was raised by Nummela~\cite{Nummela73}. Mack, Morris, and Ordman
\cite[Corollaries~3 and~4]{MackMorrisOrdman1973} state that every abelian $k_\omega$-group has
projective dimension at most one relative to the class of continuous
epimorphisms admitting continuous sections, which in the present setting
reads
\[
\pd_{\ws}(A)\leq1.
\]
If this holds, any topological abelian group of $\ws$-projective dimension at
least two must lie outside the class of abelian $k_\omega$-groups. However,
as discussed in Remark~\ref{pdim}, only the non-abelian analogue is proved
in \cite{MackMorrisOrdman1973,Nummela73}; in particular, abelian
$k_\omega$-groups, and even compact abelian groups, are not excluded a priori
as candidates.

The canonical free presentation of a topological abelian group provides a
concrete reformulation of this problem. Let
\[
0\longrightarrow K_A
\xrightarrow{j_A}
FA
\xrightarrow{\varepsilon_A}
A
\longrightarrow0
\]
be the canonical weak-split extension associated with $A$, where
\[
K_A=\Ker(\varepsilon_A).
\]
By Proposition~\ref{pd-characterization},
\[
\pd_{\ws}(A)\leq1
\]
if and only if $K_A$ is $\ws$-projective. Thus, the existence of a
topological abelian group of $\ws$-projective dimension at least two is
equivalent to the existence of a group $A$ for which the kernel $K_A$ of its
canonical free presentation fails to be $\ws$-projective.

Moreover, dimension shifting yields, for every $B\in\TA$, a natural
isomorphism
\[
\Ext_{\TA}^{2,\ws}(A,B)
\cong
\Ext_{\TA}^{1,\ws}(K_A,B)
\cong
E_{\TA}^{\ws}(K_A,B).
\]
Therefore, a possible approach to the problem is to find a topological
abelian group $A$ and a weak-split extension of $B$ by $K_A$ which is not
equivalent to the split extension.

\begin{problem}
Does there exist a topological abelian group $A$ such that
\[
\pd_{\ws}(A)\geq2?
\]
Equivalently, do there exist topological abelian groups $A$ and $B$ such that
\[
\Ext_{\TA}^{2,\ws}(A,B)\neq0?
\]
\end{problem}

\section*{Acknowledgements}
The author thanks Mar{\'\i}a~V. Ferrer-Gonz{\'a}lez and Salvador
Hern{\'a}ndez-Mu{\~n}oz for their comments and suggestions on weak-split
extensions.

The author acknowledges the use of Claude (Anthropic) as an assistant in
the revision of an earlier version of this paper, in particular for
checking and completing proofs, improving the exposition and verifying
references. The author has verified all the results and takes full
responsibility for the content.

\end{document}